\pdfoutput=1
\documentclass[11pt,a4paper]{article}
\usepackage[T1]{fontenc}
\usepackage[utf8]{inputenc}
\usepackage{lmodern}
\usepackage[a4paper,left=2.9cm,right=2.9cm,top=2.8cm,bottom=3.0cm]{geometry}
\usepackage{amsmath,amssymb,amsthm,mathtools}
\usepackage{enumitem}
\usepackage{booktabs}
\usepackage{tikz-cd}
\usepackage{microtype}
\usepackage[colorlinks=true,linkcolor=black,citecolor=black,urlcolor=black]{hyperref}

\setlist{itemsep=1pt,topsep=3pt,parsep=1pt}
\setlist[enumerate,1]{label=\textup{(\alph*)}}
\numberwithin{equation}{section}
\theoremstyle{plain}
\newtheorem{theorem}{Theorem}[section]
\newtheorem{proposition}[theorem]{Proposition}
\newtheorem{lemma}[theorem]{Lemma}
\newtheorem{corollary}[theorem]{Corollary}

\newtheorem{fact}[theorem]{Fact}

\newtheorem*{theoremD}{Theorem D}
\newtheorem*{theoremE}{Theorem E}
\theoremstyle{definition}
\newtheorem{definition}[theorem]{Definition}
\newtheorem{example}[theorem]{Example}
\newtheorem{question}[theorem]{Question}
\theoremstyle{remark}
\newtheorem{remark}[theorem]{Remark}

\newcommand{\Z}{\mathbb{Z}}
\newcommand{\Q}{\mathbb{Q}}

\newcommand{\F}{\mathbb{F}}

\newcommand{\CP}{\mathbb{CP}}
\newcommand{\CPb}{\overline{\mathbb{CP}}{}^2}
\newcommand{\RP}{\mathbb{RP}}
\newcommand{\Pq}{\mathcal{P}}
\newcommand{\ee}{\mathbf{e}}
\newcommand{\jac}[2]{\Bigl(\tfrac{#1}{#2}\Bigr)}

\newcommand{\Lt}{\widetilde{L}}

\newcommand{\eps}{\varepsilon}

\newcommand{\Zodd}{Z^{\mathrm{odd}}}
\newcommand{\Godd}{G^{\mathrm{odd}}}
\DeclareMathOperator{\Tors}{Tors}
\DeclareMathOperator{\Hom}{Hom}

\DeclareMathOperator{\im}{im}

\DeclareMathOperator{\red}{red}
\DeclareMathOperator{\hgt}{ht}

\DeclareMathOperator{\ad}{ad}

\DeclareMathOperator{\Sq}{Sq}

\newcommand{\xr}[2]{#1.#2}

\begin{document}

\title{Torsion, quadratic refinements and covers in four-dimensional gauge theory II:\\[3pt]
Crane--Yetter invariants of pointed categories and torsion backgrounds}
\author{Louis Hugo Brewis}
\date{December 2026}
\maketitle

\begin{abstract}
For a closed oriented four-manifold $X$ given by a Kirby diagram we express the Pontryagin square
$\Pq\colon H^2(X;\Z_N)\to\Z_{2N}$ through the framed link of the $2$-handles: it is the quadratic
form of the linking matrix on the group of handle $2$-cycles, which surjects onto $H^2(X;\Z_N)$
with fibres on which $\Pq$ is constant. As a consequence the Crane--Yetter state sum of the pointed
ribbon category $\mathcal C(\Z_N,q)$ with all dimensions equal to one, in the handle description
of B\"arenz and Barrett, equals the partition function $Z_{N,p}(X)$ of the $\Z_N$ two-form gauge
theory with discrete theta angle $p$. Combined with the closed formula for $Z_{N,p}(X)$ of Paper~I,
this proves the factorisation conjecture of B\"arenz and Barrett for the modularisable categories
among them and for their orthogonal sums: the invariant is the product of the
invariants of the symmetric centre and of the modularisation. For the categories that are not
modularisable, whose symmetric centre $\mathcal C(\Z_g,(-1)^y)$ has a non-trivial twist, the
normalised invariant $\widehat{CY}$ of the centre is
$|H^1(X;\Z_g)|$ on manifolds with a Spin-$\Z_N$ structure and zero on all others. We then explain
why only degree two carries weights: for bundles the independent characteristic classes lie in
degrees two and four, and the untwisted
finite gauge theories in degrees $1$, $3$, $4$ see only $b_1$, $\chi$ and the torsion. Degree one
couples to degree two through the Bockstein, as a background field in the reduced torsion classes;
with such a background the vanishing of the topological sector becomes a shift: for even
intersection form the sum is non-zero for exactly one class of torsion backgrounds modulo $gT$,
and at the levels with $v_2(p)=v_2(N)$ this class is zero iff a Spin-$\Z_N$ structure exists.
Finally the sum is evaluated for an arbitrary background in $H^2(X;\Z_N)$. All results are
illustrated by worked examples.
\end{abstract}

\tableofcontents

\section{Introduction}\label{sec:intro}

\subsection{The question}

Gauge theories with gauge group $SU(N)/\Z_N$ on a closed oriented four-manifold $X$ have sectors
labelled by the 't~Hooft flux $B\in H^2(X;\Z_N)$ \cite{tH79,tH81}. For $N$ even they come in
versions labelled by $p\in\Z_{2N}$, which weight the sector $B$ by
$\Theta_p(B)=\exp(2\pi i\,p\,\Pq(B)/2N)$, where $\Pq$ is the Pontryagin square
\cite{AST,KS,GKSW}. If $Z_{SU(N)}[X;B]$ denotes the $SU(N)$ theory coupled to a background $B$ for
its $\Z_N$ one-form symmetry,
\begin{equation}\label{eq:gauging}
Z_{(SU(N)/\Z_N)_p}(X)=\frac{|H^0(X;\Z_N)|}{|H^1(X;\Z_N)|}\sum_{B\in H^2(X;\Z_N)}\Theta_p(B)\,Z_{SU(N)}[X;B],
\end{equation}
and replacing every $Z_{SU(N)}[X;B]$ by $1$ gives the \emph{topological sector}
\begin{equation}\label{eq:ZNp-intro}
Z_{N,p}(X)=\frac{N}{|H^1(X;\Z_N)|}\sum_{B\in H^2(X;\Z_N)}\exp\bigl(2\pi i\,p\,\Pq(B)/2N\bigr),
\end{equation}
the partition function of the $\Z_N$ two-form gauge theory with label $p$ \cite{KT,GKSW}. Paper~I
\cite{BrI} evaluates \eqref{eq:ZNp-intro} on every $X$ (Theorem~\ref{thm:main}, recalled in
Section~\ref{sec:recall}). This paper asks two further questions. First: is $Z_{N,p}$ a known
state-sum invariant, and what does the evaluation say about it? Second: the sum
\eqref{eq:ZNp-intro} only involves degree two; what do the other cohomological degrees contribute?

\subsection{Main results}

\begin{theoremD}[Theorems \ref{thm:handle}, \ref{thm:CY}, \ref{thm:BB}]
Let $q$ be a quadratic form on $\Z_N$ and $\mathcal C(\Z_N,q)$ the corresponding pointed ribbon
fusion category in which all simple objects have dimension $1$. Then the Crane--Yetter state
sum of $\mathcal C(\Z_N,q)$ is the topological
sector: $CY_{\mathcal C(\Z_N,q_p)}(X)=Z_{N,p}(X)$ for every closed connected oriented smooth
four-manifold $X$, and the normalised invariant of B\"arenz and Barrett is
$\widehat{CY}_{\mathcal C(\Z_N,q_p)}(X)=N^{1-\chi(X)}Z_{N,p}(X)$. If $\mathcal C(\Z_N,q)$ is
modularisable, each of these invariants is the product of the invariants of
its symmetric centre and of its modularisation, as conjectured by B\"arenz and Barrett
\cite{BB}. If it is not modularisable, which happens exactly when $N$ is even and
$v_2(p)=v_2(N)$, the symmetric centre $\mathcal C(\Z_g,y\mapsto(-1)^y)$ has a non-trivial
twist, its normalised invariant $\widehat{CY}$ is $|H^1(X;\Z_g)|$ on
manifolds with a Spin-$\Z_N$ structure and $0$ on all others \textup{(}so its state sum $CY$
is $g^{\chi(X)-1}|H^1(X;\Z_g)|$, respectively $0$\textup{)}, and the invariant of
$\mathcal C(\Z_N,q)$ is the product of this with the invariant of a modular category.
\end{theoremD}

The identification rests on a formula for the Pontryagin square in a Kirby diagram
(Theorem~\ref{thm:handle}), which is independent of category theory: for a diagram with $h_1$
dotted circles and $h_2$ framed $2$-handles with linking matrix $\Lambda$, the handle
$2$-cycles $Z_2(\Z_N)\subseteq\Z_N^{h_2}$ map onto $H^2(X;\Z_N)$, and $\Pq$ pulls back to
$x\mapsto x^T\Lambda x\bmod 2N$. The factorisation then follows from the evaluation of Paper~I.
Orthogonal sums of cyclic forms are treated in Corollary~\ref{cor:BBsum}.

\medskip\noindent\textbf{The other degrees.} For bundles with connected structure group the
independent characteristic classes lie in degrees two and four, since
$\pi_2(G)=0$; the untwisted $\Z_N$ gauge theories in degrees $1$, $3$, $4$ see only $b_1$,
$\chi$ and $T$ (Proposition~\ref{prop:qform}). Degree one couples to degree two through the
Bockstein, as a background field in the reduced torsion classes $R_N=\rho_N(T)$, and with such a
background the vanishing in Theorem~A of Paper~I \textup{(}Theorem~\ref{thm:main}
below\textup{)} becomes a shift.

\begin{theoremE}[Theorem \ref{thm:background}]
Let $N$ be even, $p\in\Z$, $g=\gcd(p,N)$, and let $L$ be even. For $u\in T$ the twisted sum
$\sum_{x}\Theta_p(x)\,\ee(b_N(x,\rho_Nu)/N)$ is non-zero for exactly one class of $u$ in $T/gT$,
namely $0$ if $v_2(p)\ne v_2(N)$ and $\frac g2\tau$, with $w_2(X)=\rho_2(\tau)$, if
$v_2(p)=v_2(N)$. If $v_2(p)=v_2(N)$, that class is zero iff $X$ admits a Spin-$\Z_N$
structure.
\end{theoremE}

A $\Z_N$ gauge field in degree one coupled through the Bockstein gives
Corollary~\ref{cor:coupled}, Remark~\ref{rem:actions} computes the weights pairing degrees one
and three, and Theorem~\ref{thm:anybackground} evaluates the sum for an arbitrary background
$C\in H^2(X;\Z_N)$, on every $X$: it vanishes unless $C+c\in gH^2(X;\Z_N)$, where $c$ is zero
if $v_2(p)\ne v_2(N)$ and is the image of $w_2(X)$ under $\Z_2\to\Z_N$ otherwise, and on these
backgrounds it has the absolute value $|T/NT|\,|T/gT|\,(Ng)^{b_2/2}$.

\subsection{Relation to earlier work}

The Crane--Yetter state sum was defined for modular categories in \cite{CY93} and for
semisimple ribbon categories that need not be modular in \cite{CKY}. B\"arenz and Barrett
\cite{BB} describe it in terms of handle decompositions and generalise it; they conjecture
that for a modularisable category the
invariant is the product of the invariants of the symmetric centre and of the modularisation
\cite[Conj.~8.1]{BB}. The conjecture concerns modularisable categories; categories whose
symmetric centre has a non-trivial twist are not treated there. For abelian braided
categories with trivial associator the state sum on a triangulation is written as a sum over
two-form fields with a quadratic weight by Cheng, Tantivasadakarn and Wang
\cite[Sec.~IV.A]{CTW}, without evaluating it. Delcamp and
Tiwari \cite{DT} relate two-form gauge models to Walker--Wang models and compute partition
functions when the cohomology has no torsion, and Thorngren \cite{Thorngren} derives a
canonical form for the more general $2$-group gauge theories. Hsin, Lam and Seiberg \cite[App.~E]{HLS} argue
that at label $p$ the two-form theory is a $\Z_{\gcd(p,N)}$ gauge theory, twisted by a coupling to
$w_2$ exactly when $v_2(p)=v_2(N)$; Theorem~D is the state-sum form of this statement. Apte,
C\'ordova and Lam \cite[App.~A, B]{ACL} evaluate \eqref{eq:ZNp-intro} with a background field on
simply connected manifolds, whose cohomology is torsion free; there the sum is supported on
the backgrounds that are congruent modulo $\gcd(p,N)$ to a multiple of the Wu class.
Theorem~E is the counterpart for torsion: it treats the backgrounds in $R_N$ on manifolds on
which $w_2$ is the reduction of a torsion class. To the author's knowledge the conjecture of
\cite{BB} is open; a search of the arXiv and of the works citing \cite{BB}, repeated in
November and December 2026, found no proof, also not of the cyclic pointed case. This is a statement about the search, not a priority claim.

\medskip\noindent\textbf{What is new.} That the Crane--Yetter state sum of a pointed category
is a two-form gauge theory is expected from the works above. The contributions here are: the
formula for the Pontryagin square in a Kirby diagram
with dotted circles, valid with torsion and proved by a relative argument
(Theorem~\ref{thm:handle}); the identification of the
Crane--Yetter invariant of every cyclic pointed category with the two-form gauge theory,
including the normalisations; the
proof of the factorisation conjecture for the modularisable ones and their orthogonal sums;
the separate evaluation of the categories that are not modularisable; and the evaluation of
the twisted sums with torsion backgrounds and with arbitrary backgrounds.

\subsection{Outline}

Section~\ref{sec:prelim} recalls the cohomological background and the results of Paper~I that
are used. Section~\ref{ch:cy} proves the handle formula and Theorem~D. Section~\ref{ch:degrees}
treats the other cohomological degrees and the sums with background fields. Section~\ref{sec:openII} lists
open problems and Appendix~\ref{app:checks} describes the computer checks.

\subsection{The series}\label{sec:series}

This paper is part of a series of four under the common title \emph{Torsion, quadratic
refinements and covers in four-dimensional gauge theory}. All four papers study one object, the finite group $H^2(X;\Z_N)$ with its cup pairing, its
Pontryagin square and the submodule of reduced torsion classes.

\begin{itemize}
\item \textbf{Paper I} \cite{BrI}: the torsion form, lifting to $U(N)$, and the evaluation of the
topological sector $Z_{N,p}(X)$ at every level (Theorems A, B, C).
\item \textbf{Paper II} \cite{BrII}: the Pontryagin square in a Kirby diagram, the identification
of $Z_{N,p}$ with the Crane--Yetter invariant of the pointed category $\mathcal C(\Z_N,q_p)$, the
factorisation conjecture of B\"arenz and Barrett for these categories, and the gauge theories
in the other cohomological degrees, including torsion background fields (Theorems D, E below).
\item \textbf{Paper III} \cite{BrIII}: the instantons on the Enriques surface in the flux
sectors that do not lift to $U(2)$ (Theorem F), with the behaviour of flux sectors and of
instantons along covers on which the result rests, and optimal killing degrees on the
four-torus.
\item \textbf{Paper IV} \cite{BrIV}: lattice Yang--Mills theory with flux and discrete theta
angle on an arbitrary triangulated four-manifold and its limits (Theorem G), with the
description of the global forms as lifted Lagrangians of a Heisenberg group, and flux sectors
that extend over fillings.
\end{itemize}

Each paper is self-contained up to statements quoted from the others, which are recalled where
they are used. A reference such as Theorem~I.4.8 is to Theorem~4.8 of Paper~I, and similarly
for II, III, IV. The main theorems of the series are lettered consecutively: A, B, C in
Paper~I, D, E in Paper~II, F in Paper~III and G in Paper~IV.

\subsection{Conventions}\label{sec:conv}

Manifolds are smooth; unless said otherwise $X$ is a closed, connected, oriented
four-manifold. $\Z_n=\Z/n\Z$ (never the $n$-adic integers), $\ee(t)=e^{2\pi i t}$, and
$[S]\in\{0,1\}$ is the truth value of a statement $S$. For integers $p,N$ with $N\ge1$ we
put $\gcd(0,N)=N$. For an abelian group $A$, $A[n]=\{a: na=0\}$; for finite $A$,
$|A[n]|=|A/nA|$. We fix
\[
T=\Tors H^2(X;\Z),\quad T'=\Tors H^3(X;\Z)\cong T,\quad L=H^2(X;\Z)/T,
\]
\[
b=b_2(X),\qquad r=\dim_{\F_2}T/2T,
\]
\[
H_N=H^2(X;\Z_N),\quad H=H_2,\quad h=\dim_{\F_2}H=b+2r,\quad R_N=\rho_N(T),\quad R=R_2.
\]
$b_N(x,y)=\langle x\cup y,[X]\rangle\in\Z_N$ is the cup pairing on $H_N$ (the letter $b$
also denotes $b_2(X)$; the meaning is clear from the context), $w=w_2(X)$, and
$\red\colon H^2(X;\Z_N)\to H^2(X;\Z_{N_1})$ is reduction for $N_1\mid N$ (written $\red_2$
if $N_1=2$). For a subset $S$ of a module with a symmetric pairing, $S^\perp$ is its
annihilator; $S$ is a \emph{Lagrangian} if $S^\perp=S$. $\jac an$ is the Jacobi symbol for
odd $n\ge1$, with $\jac a1=1$; whenever it occurs, its arguments are coprime. A \emph{cover}
is a connected covering map, finite unless said otherwise. ``Dimension'' of a moduli space
means expected dimension unless regularity is stated.

Parts of this series grew out of the author's preprint series \emph{Towers, torsion and
monodromy in gauge theory}. Computer checks are described in Appendix~\ref{app:checks}.

\section{Preliminaries}\label{sec:prelim}

We collect the background from algebraic topology that is used, following \cite[Section~2]{BrI}, and recall the results of the companion papers that are needed.

\subsection{Cohomology of a four-manifold with torsion}

For $N\ge2$ let $\beta_N\colon H^k(Y;\Z_N)\to H^{k+1}(Y;\Z)$ be the Bockstein homomorphism of
$0\to\Z\xrightarrow{N}\Z\to\Z_N\to0$, and $\delta\colon H^k(Y;\Q/\Z)\to H^{k+1}(Y;\Z)$ that of
$0\to\Z\to\Q\to\Q/\Z\to0$.

\begin{fact}[\cite{Hatcher,MS}]\label{fact:basic}
Let $X$ be a closed connected oriented four-manifold and $N\ge2$.
\begin{enumerate}
\item The sequence $H^2(X;\Z)\xrightarrow{N}H^2(X;\Z)\xrightarrow{\rho_N}H^2(X;\Z_N)
\xrightarrow{\beta_N}H^3(X;\Z)\xrightarrow{N}H^3(X;\Z)$ is exact. So
$\ker\rho_N=N\,H^2(X;\Z)$, $\ker\beta_N=\im\rho_N$, and $\beta_N$ maps $H_N$ onto $T'[N]$.
On $H^1(X;\Z_2)$, $\rho_2\beta_2=\Sq^1$ and $\Sq^1u=u\cup u$.
\item The cup pairing $b_N$ on $H_N$ is perfect, and the intersection form on $L$ is
unimodular.
\item $T'=\Tors H^3(X;\Z)\cong\Tors H_1(X;\Z)\cong T$, and $H^1(X;\Z)$ is free of rank $b_1$.
\item $|H^1(X;\Z_N)|=N^{b_1}|T/NT|$ and $|H^2(X;\Z_N)|=N^{b_2}|T/NT|^2$.
\item $\chi(X)=2-2b_1+b_2$.
\item \textup{(Wu)} $x\cup x=w_2(X)\cup x$ for all $x\in H^2(X;\Z_2)$.
\item \textup{(Linking pairing)} For $a\in T$ and $c\in T'$ choose $\gamma\in H^2(X;\Q/\Z)$ with
$\delta\gamma=c$ and put $\lambda(a,c)=\langle a\cup\gamma,[X]\rangle\in\Q/\Z$. This is well
defined, and $\lambda\colon T\times T'\to\Q/\Z$ is perfect.
\end{enumerate}
\end{fact}

\begin{lemma}[linking formula]\label{lem:linking}
For $a\in T$ and $x\in H^2(X;\Z_m)$, $\lambda(a,\beta_mx)=\frac1m\langle\rho_m(a)\cup
x,[X]\rangle$ in $\frac1m\Z/\Z$.
\end{lemma}

\begin{proof}
Let $\iota\colon\Z_m\to\Q/\Z$, $\iota(1)=\frac1m$. The coefficient sequence
$0\to\Z\xrightarrow{m}\Z\to\Z_m\to0$ maps to $0\to\Z\to\Q\to\Q/\Z\to0$ by the identity,
$n\mapsto n/m$ and $\iota$, so $\delta(\iota_*x)=\beta_mx$ by naturality of connecting
homomorphisms. Hence $\gamma=\iota_*x$ is admissible in Fact~\ref{fact:basic}(g), and
$a\cup\iota_*x=\iota_*(\rho_m(a)\cup x)$ because the pairing $\Z\otimes\Q/\Z\to\Q/\Z$
restricted to $\Z\otimes\Z_m$ factors through $\rho_m\otimes1$.
\end{proof}

\noindent In diagram form, the proof is the commutativity of the ladder of coefficient
sequences and of the square of connecting homomorphisms that it induces:
\[
\begin{tikzcd}[column sep=2em]
0\arrow[r] & \Z\arrow[r,"m"]\arrow[d,equal] & \Z\arrow[r]\arrow[d,"1/m"] & \Z_m\arrow[r]\arrow[d,"\iota"] & 0\\
0\arrow[r] & \Z\arrow[r] & \Q\arrow[r] & \Q/\Z\arrow[r] & 0
\end{tikzcd}
\qquad
\begin{tikzcd}[column sep=2em]
H^2(X;\Z_m)\arrow[r,"\beta_m"]\arrow[d,"\iota_*"'] & H^3(X;\Z)\arrow[d,equal]\\
H^2(X;\Q/\Z)\arrow[r,"\delta"] & H^3(X;\Z)
\end{tikzcd}
\]

\begin{example}[the linking formula on the Enriques surface]\label{ex:linkenriques}
For the Enriques surface (Fact~\xr{I}{2.17}) $T=\{0,K_X\}$ and $T'\cong\Z_2$. Take
$m=2$, $a=K_X$ and $x\in H^2(X;\Z_2)$. \emph{Step 1.} $\rho_2(K_X)=w_2(X)$, so the lemma
reads $\lambda(K_X,\beta_2x)=\frac12\langle w_2(X)\cup x,[X]\rangle\in\frac12\Z/\Z$.
\emph{Step 2.} $\lambda$ is perfect on $\Z_2\times\Z_2$, so $\lambda(K_X,c)=\frac12$ for the
generator $c$ of $T'$; hence $\beta_2x=c$ iff $\langle w_2(X)\cup x,[X]\rangle=1$ and
$\beta_2x=0$ otherwise. \emph{Step 3.} The linear form $x\mapsto\langle w_2(X)\cup
x,[X]\rangle$ on the $12$-dimensional space $H^2(X;\Z_2)$ is non-zero, so its kernel has
$2^{11}=2048$ elements: exactly half of the $4096$ classes have $\beta_2x=0$, i.e.\ are
reductions of integral classes. This is the count of Corollary~\xr{I}{3.19}.
\end{example}

\subsection{The Pontryagin square}

Steenrod's cup-one product $\cup_1\colon C^p(Y)\times C^q(Y)\to C^{p+q-1}(Y)$ on integral
cochains is a natural chain homotopy between $u\cup v$ and $\pm v\cup u$ \cite{Steenrod,MT}.

\begin{fact}[Pontryagin square \cite{Whitehead,Steenrod,MT}; see also \cite{KT,GKSW}]\label{fact:pont}
Let $N$ be even and $x\in H^2(Y;\Z_N)$. Let $u\in C^2(Y;\Z)$ be an integral cochain whose
reduction mod $N$ is a cocycle representing $x$, so that $\delta u\in N\,C^3(Y;\Z)$. Then
\[
Q(u)=u\cup u+u\cup_1\delta u
\]
is a cocycle modulo $2N$, and its class $\Pq(x)=\Pq_N(x)\in H^4(Y;\Z_{2N})$ depends only on
$x$. The resulting map $\Pq\colon H^2(Y;\Z_N)\to H^4(Y;\Z_{2N})$ satisfies:
\begin{enumerate}[label=\textup{(P\arabic*)}]
\item $\Pq(\rho_N\hat x)=\hat x\cup\hat x \bmod 2N$ for $\hat x\in H^2(Y;\Z)$;
\item $\Pq(x+y)=\Pq(x)+\Pq(y)+2\,(x\cup y)$, where $2\colon H^4(Y;\Z_N)\to H^4(Y;\Z_{2N})$;
\item $\Pq(x)\equiv x\cup x \pmod N$;
\item $\Pq(kx)=k^2\Pq(x)$ for $k\in\Z$, and $\Pq(f^*x)=f^*\Pq(x)$ for every map $f$.
\end{enumerate}
The same holds for the simplicial cochains of an ordered simplicial complex.
\end{fact}

On a closed oriented four-manifold we identify $H^4(X;\Z_{2N})=\Z_{2N}$ and regard $\Pq$ as a
function $H_N\to\Z_{2N}$; by (P2) and (P3) it is a quadratic refinement of the cup pairing
$b_N$. For $N=2$, (P3) and Wu's formula give $\Pq(x)\equiv b(x,w)\pmod2$.

\begin{lemma}[coefficient naturality]\label{lem:natural}
Let $N$ be even, $N_1\mid N$, and $\red\colon H^2(X;\Z_N)\to H^2(X;\Z_{N_1})$ the reduction.
For $x\in H_N$:
\begin{enumerate}
\item if $N_1$ is even, $\Pq_N(x)\equiv\Pq_{N_1}(\red x)\pmod{2N_1}$;
\item for every $N_1\mid N$, $\Pq_N(x)\equiv\langle\red x\cup\red x,[X]\rangle\pmod{N_1}$;
\item $\Pq_N(x)\equiv\langle w_2(X)\cup\red_2x,[X]\rangle\pmod2$.
\end{enumerate}
\end{lemma}

\begin{proof}
Let $u$ be an integral lift of a cocycle representative of $x$, so $\delta u=Ny$.
(a) Since $N_1\mid N$, $\delta u\in N_1C^3$, so $u$ is also an integral lift of a cocycle
representative of $\red x$, and by Fact~\ref{fact:pont} for $N_1$ the class
$\Pq_{N_1}(\red x)$ is represented by the same cochain $Q(u)$, reduced modulo $2N_1$.
(b) $u\cup_1\delta u=N(u\cup_1y)\equiv0\pmod{N_1}$, so $Q(u)\equiv u\cup u$, which
represents $\red x\cup\red x$. (c) is (b) with $N_1=2$ and Wu's formula.
\end{proof}

Part (a) is the instance, for $\Z_N\to\Z_{N_1}$, of the naturality of Whitehead's quadratic
functor $\Gamma$ in the coefficient group \cite{Whitehead}.

\subsection{Bundles, fluxes and instanton numbers}\label{sec:bundles}

A principal $PSU(N)$-bundle $P\to Y$ has an obstruction class $w(P)\in H^2(Y;\Z_N)$ to
lifting along $\Z_N\to SU(N)\to PSU(N)$, its \emph{'t~Hooft flux}; it is natural, and for
$N=2$, $PSU(2)=SO(3)$ and $w(P)=w_2(P)$. Over a closed oriented four-manifold the
\emph{instanton number} is $k(P)=-\frac1{2N}\langle p_1(\ad P),[X]\rangle$. For $P=E/\Z_N$
with $E$ an $SU(N)$-bundle, $k(P)=c_2(E)$; for a $U(N)$-bundle $\tilde E$ with
projectivisation $P$,
\begin{equation}\label{eq:kUN}
k(P)=c_2(\tilde E)-\tfrac{N-1}{2N}\,c_1(\tilde E)^2.
\end{equation}

\begin{fact}\label{fact:bundles}
\begin{enumerate}
\item \textup{(Dold--Whitney \cite{DW})} $SO(3)$-bundles $E$ over $X$ are classified by the
pair $(w_2(E),p_1(E))$, which satisfies $p_1(E)\equiv\Pq(w_2(E))\pmod4$; every such pair
occurs.
\item \textup{(Lifting)} $P$ lifts to $U(N)$ iff $\beta_Nw(P)=0$. Over a complex of
dimension at most four every class in $H^2(\,\cdot\,;\Z_N)$ is the flux of some
$PSU(N)$-bundle.
\item \textup{(Woodward \cite{Woodward})} Two $PSU(N)$-bundles over $X$ with the same flux and
the same instanton number are isomorphic, and for $N$ even
$k(P)\equiv-\frac{N-1}{2N}\Pq(w(P))\pmod1$ \textup{(}see also \cite{AST}\textup{)}.
\item \textup{(\cite{AHS,DK})} For an anti-self-dual connection $A$ the index of the operator
$d_A^*\oplus d_A^+$ from $\Omega^1(\ad P)$ to $\Omega^0(\ad P)\oplus\Omega^+(\ad P)$, i.e.\
$\dim H^1_A-\dim H^0_A-\dim H^2_A$ for the cohomology of the deformation complex, is
$4Nk-(N^2-1)(1-b_1+b_2^+)$ for $SU(N)$ and $-2p_1(E)-3(1-b_1+b_2^+)$ for $SO(3)$. We call it
the expected dimension.
\end{enumerate}
\end{fact}

The first statement of (b) follows from the map of central extensions from
$\Z_N\to SU(N)\to PU(N)$ to $U(1)\to U(N)\to PU(N)$, since the composite
$H^2(X;\Z_N)\to H^2(X;\underline{U(1)})\cong H^3(X;\Z)$ is $\beta_N$. The congruence in (c)
is used in this series in three situations: for $N=2$, where it is (a); for $U(N)$-liftable
bundles, where it follows from \eqref{eq:kUN} and (P1); and in general in
Corollary~\xr{III}{4.3}, Corollary~\xr{IV}{5.7} and Proposition~\xr{IV}{4.13},
where we rely on \cite{Woodward}.

\subsection{Results from the companion papers}\label{sec:recall}

The following statements are proved in the papers indicated and are used below without proof. Their numbering here is local; the number in the home paper is given in brackets.

\begin{theorem}[{the torsion Lagrangian; \cite[Theorem~3.2]{BrI}}]\label{thm:lagr}
Let $N\ge2$.
\begin{enumerate}
\item $R_N\cong T/NT$, $A_N\cong L/NL$, $\im\rho_N=A_N\oplus R_N$, and
$R_N^\perp=\im\rho_N=\ker\beta_N$.
\item $b_N|_{R_N}=0$, and for $N$ even $\Pq|_{R_N}=0$ in $\Z_{2N}$.
\item For $t\in T$ and $x\in H_N$, $b_N(\rho_Nt,x)=N\lambda(t,\beta_Nx)$, where
$N\colon\frac1N\Z/\Z\xrightarrow{\cong}\Z_N$. The induced pairing
$R_N\times H_N/R_N^\perp\to\Z_N$ is perfect; via $\beta_N\colon H_N/R_N^\perp\cong T'[N]$ it is
the linking pairing $T/NT\times T'[N]\to\frac1N\Z/\Z$.
\item $H_N=A_N\perp M_N$ with $M_N=A_N^\perp\supseteq R_N$, $|M_N|=|R_N|^2$, and $R_N$ is a
Lagrangian of $M_N$. For $N$ even, on $A_N\cong L/NL$, $\Pq(\rho_N\hat x)=\hat x^2\bmod 2N$.
\item $w_2(X)\in R^\perp=\im\rho_2$. Moreover $w_2(X)\in R$ if and only if $L$ is even.
\end{enumerate}
\end{theorem}

\begin{theorem}[{$U(N)$-lifts; \cite[Theorem~3.16]{BrI}}]\label{thm:lift}
Let $N\ge2$ and let $P$ be a $PSU(N)$-bundle on $X$ with flux $x=w(P)\in H_N$. The following
are equivalent: \textup{(i)} $P$ lifts to $U(N)$; \textup{(ii)} $\beta_Nx=0$; \textup{(iii)}
$x\in R_N^\perp$, i.e.\ $\langle x\cup\rho_N(t),[X]\rangle=0$ for all $t\in T$; \textup{(iv)}
$\lambda(t,\beta_Nx)=0$ for all $t\in T$; \textup{(v)} $x=\rho_N(\hat c)$ for some
$\hat c\in H^2(X;\Z)$. If $\tilde P$ is a $U(N)$-lift, then $x=\pm\rho_N(c_1(\tilde P))$,
the sign depending only on conventions. Exactly $|H_N|(1-|T/NT|^{-1})$ of the flux sectors
are not $U(N)$-liftable.
\end{theorem}

\begin{definition}[{\cite[Definition~4.1]{BrI}}]\label{def:Z}
For $N$ even and $p\in\Z$ the \emph{topological sector} is
\[
Z_{N,p}(X)=\frac{|H^0(X;\Z_N)|}{|H^1(X;\Z_N)|}\sum_{B\in H^2(X;\Z_N)}\ee\Bigl(\frac{p\,\Pq(B)}{2N}\Bigr)
=\frac{N}{|H^1(X;\Z_N)|}\,G_X(p).
\]
It depends on $p$ only modulo $2N$. We write $h^1=\dim H^1(X;\F_2)=b_1+r$.
\end{definition}

\begin{theorem}[{known cases; \cite[Theorem~4.2]{BrI}}]\label{thm:known}
\begin{enumerate}
\item $Z_{2,0}=2^{\chi-1+h^1}$, $Z_{2,1}=\overline{Z_{2,3}}=2^{\chi/2}e^{2\pi i\sigma/8}$, and
$Z_{2,2}=[X\text{ spin}]\,2^{\chi-1+h^1}$.
\item For $N$ even and $p\ge1$ prime to $N$,
$Z_{N,p}(X)=N^{\chi/2}\varphi(p,N)^{\sigma}=N^{\chi/2}\jac Np^{\sigma}e^{\pi ip\sigma/4}$,
independently of the torsion.
\item $Z_{N,0}(X)=N^{\chi-1}|H^1(X;\Z_N)|$.
\end{enumerate}
\end{theorem}

\begin{theorem}[{all levels, arbitrary torsion; \cite[Theorem~4.8]{BrI}}]\label{thm:main}
Let $X$ be a closed connected oriented four-manifold, $N$ even and $p\in\Z$. Then
\[
G_X(p)=\eps_X(N,p)\,|T/NT|\,|T/gT|\,G_L(p),\qquad
Z_{N,p}(X)=\eps_X(N,p)\,N^{1-b_1}\,|T/gT|\,G_L(p),
\]
with the lattice Gauss sum $G_L(p)$ of Lemma~\xr{I}{2.9}. In particular:
\begin{enumerate}
\item if $v_2(p)\ne v_2(N)$, then $Z_{N,p}(X)=N^{1-b_1}|T/gT|\,G_L(p)\ne0$;
\item if $v_2(p)=v_2(N)$, then $Z_{N,p}(X)\neq0$ iff $w_2(X)\in\rho_2(T[N/2])$, and in that
case $L$ is even and
$Z_{N,p}(X)=N^{1-b_1}g^{b_2}N_1^{b_2/2}\,|T/gT|\,\jac{2p_1}{N_1}^{b_2}\eps_{N_1}^{\sigma}$.
\end{enumerate}
\end{theorem}

\begin{theorem}[{existence of Spin-$\Z_N$ structures; \cite[Theorem~4.11]{BrI}}]\label{thm:spinZN}
Let $N$ be even. $X$ admits a Spin-$\Z_N$ structure iff $w_2(X)\in\rho_2(T[N/2])$.
Consequently, for $v_2(p)=v_2(N)$,
\[
Z_{N,p}(X)\ne0\iff X\text{ admits a Spin-}\Z_N\text{ structure.}
\]
\end{theorem}

\begin{corollary}[{\cite[Corollary~4.14]{BrI}}]\label{cor:ht}
\begin{enumerate}
\item $\hgt(X)=0$ iff $X$ is spin; $\hgt(X)<\infty$ iff $L$ is even, iff $X$ admits a
spin$^c$ structure with torsion $c_1$; and $2^{\hgt(X)}$ is then the least order of such a
$c_1$.
\item For $N$ even, $X$ admits a Spin-$\Z_N$ structure iff $\hgt(X)\le v_2(N)-1$. So existence
depends only on $v_2(N)$.
\item For $a\ge1$: $Z_{2^a,2^a}(X)\neq0$ iff $\hgt(X)\le a-1$. Hence the sequence
$(Z_{2^a,2^a}(X))_{a\ge1}$ determines $\hgt(X)$.
\item If the $2$-primary part of $T$ has exponent at most $2$, then
$\hgt(X)\in\{0,1,\infty\}$.
\end{enumerate}
\end{corollary}

\begin{theorem}[{all levels, odd $N$, arbitrary torsion; \cite[Theorem~4.19]{BrI}}]\label{thm:odd}
Let $N\ge3$ be odd, $a\in\Z$, $g=\gcd(a,N)$, $N_1=N/g$, $a_1=a/g$. Then
\[
\Zodd_{N,a}(X)=N^{1-b_1}\,|T/gT|\,\Godd_L(a)
=N^{1-b_1}\,|T/gT|\,g^{b_2}N_1^{b_2/2}\jac{a_1}{N_1}^{b_2}\eps_{N_1}^\sigma\neq0.
\]
\end{theorem}

\begin{corollary}[{\cite[Corollary~4.20]{BrI}}]\label{cor:odd}
Let $N$ be odd.
\begin{enumerate}
\item If $\gcd(a,N)=1$, then $\Zodd_{N,a}(X)=N^{\chi/2}\bigl(\jac aN\eps_N\bigr)^\sigma$,
independently of the torsion; and $\Zodd_{N,0}(X)=N^{\chi-1}|H^1(X;\Z_N)|$.
\item The function $(N,a)\mapsto\Zodd_{N,a}(X)$ determines and is determined by
$(b_1,b_2,\sigma\bmod4,T_{\mathrm{odd}})$, where $T_{\mathrm{odd}}$ is the odd part of $T$.
So the odd sector sees neither the $2$-primary torsion, nor the spin type, nor
$\sigma\bmod8$.
\end{enumerate}
\end{corollary}

\begin{corollary}[{a twisted $\Z_g$ gauge theory times an invertible theory; \cite[Corollary~4.21]{BrI}}]\label{cor:product}
Let $N$ be even, $p\in\Z$, and let $Z_{g,0}(X)=g^{\chi-1}|H^1(X;\Z_g)|$ be the untwisted
$\Z_g$ two-form gauge theory \textup{(}$Z_{1,0}=1$\textup{)}. Put
$Z^{\mathrm{inv}}_{N_1,p_1}=Z_{N_1,p_1}$ if $N_1$ is even,
$Z^{\mathrm{inv}}_{N_1,p_1}=\Zodd_{N_1,2p_1}$ if $N_1\ge3$ is odd, and
$Z^{\mathrm{inv}}_{1,p_1}=1$; these are invertible theories, of modulus $N_1^{\chi/2}$. Then
\[
Z_{N,p}(X)=\eps_X(N,p)\cdot Z_{g,0}(X)\cdot Z^{\mathrm{inv}}_{N_1,p_1}(X).
\]
For $v_2(p)=v_2(N)$ the product of the first two factors is
\[
\frac{g}{|H^1(X;\Z_g)|}\sum_{b\in H^2(X;\Z_g)}(-1)^{\langle w_2(X)\cup\red_2b,[X]\rangle},
\]
the $\Z_g$ two-form gauge theory with the coupling $\pi\int w_2\cup b$.
\end{corollary}

\begin{proposition}[{products with a circle; \cite[Proposition~4.33]{BrI}}]\label{prop:circle}
Let $M$ be a closed connected oriented three-manifold, $\beta=b_1(M)$,
$T_M=\Tors H_1(M;\Z)$ and $X=S^1\times M$. Then $b_1=\beta+1$, $b_2=2\beta$,
$\chi=\sigma=0$, $T\cong T_M$, $L\cong U^\beta$, $X$ is spin, and for every even $N$ and
every $p$
\[
Z_{N,p}(S^1\times M)=g^\beta\,|T_M/gT_M|=|H^1(M;\Z_g)|=|H^2(M;\Z_g)|.
\]
For odd $N$ the same holds for $\Zodd_{N,a}$ with $g=\gcd(a,N)$.
\end{proposition}

\section{The Crane--Yetter invariant of pointed ribbon categories}\label{ch:cy}

The sum $Z_{N,p}(X)$ was defined cohomologically. This section identifies it with a state
sum invariant: the Crane--Yetter invariant \cite{CY93,CKY}, in the form given to it by
B\"arenz and Barrett \cite{BB} for ribbon fusion categories that need not be modular, of the
pointed category $\mathcal C(\Z_N,q_p)$. The identification rests on a formula for the
Pontryagin square in terms of a Kirby diagram (Theorem~\ref{thm:handle}), which is proved
here and is independent of category theory. Together with Paper~I \cite{BrI} it proves,
for the modularisable ones among these categories, a conjecture of B\"arenz and Barrett on the
factorisation of the invariant, and it evaluates the invariant of those that are not
modularisable, whose symmetric centre has a non-trivial twist (Theorem~\ref{thm:BB}).

The definitions and results quoted from \cite{BB}, from the theory of pointed braided
categories and from Kirby calculus are stated as Facts. Relative to these Facts the proofs
are complete.

\subsection{The Pontryagin square in a handle decomposition}\label{sec:handles}

Let $X$ be a closed connected oriented smooth four-manifold with a handle decomposition with
one $0$-handle, $h_1$, $h_2$, $h_3$ handles of index $1,2,3$ and one $4$-handle; so
$\chi(X)=2-h_1+h_2-h_3$. Let $X_1$ be the union of the $0$- and $1$-handles, $W$ the union
of the handles of index at most two, and $V=X\smallsetminus\mathrm{int}\,W$, so that
$X=W\cup V$ and $V\cong\natural^{h_3}S^1\times B^3$.

\begin{fact}[Kirby diagrams \cite{GS,Kirby}]\label{fact:kirby}
\begin{enumerate}
\item In dotted circle notation, the decomposition is described by a link in
$S^3=\partial B^4$ consisting of an unlink $U=U_1\sqcup\dots\sqcup U_{h_1}$ and a framed
link $K=K_1\sqcup\dots\sqcup K_{h_2}$ in the complement of $U$: if $D_k\subset B^4$ are
disjoint properly embedded discs with $\partial D_k=U_k$, obtained by pushing spanning discs
into the interior, then $X_1=B^4\smallsetminus\bigsqcup\nu(D_k)$, and $W$ is obtained from
$X_1$ by attaching $2$-handles along $K$.
\item With suitable orientations, $H_1(X_1;\Z)=\Z^{h_1}$, the class of $K_i$ is
$(m_{ki})_k$ with $m_{ki}=\mathrm{lk}(U_k,K_i)$, and the handle chain complex of $X$ is
$\Z\xrightarrow{0}\Z^{h_3}\xrightarrow{\partial_3}\Z^{h_2}\xrightarrow{M}\Z^{h_1}
\xrightarrow{0}\Z$ with $M=(m_{ki})$.
\item Let $W^+=W\cup\bigsqcup\nu(D_k)$ be the manifold described by $K$ alone, i.e.\ $B^4$
with $2$-handles attached along $K$. Then $H_2(W^+;\Z)=\Z^{h_2}$ with basis the cores of the
$2$-handles capped off in $B^4$, and its intersection form is the linking matrix
$\Lambda=(\mathrm{lk}(K_i,K_j))$ of $K$ in $S^3$, with the framings on the diagonal.
\end{enumerate}
\end{fact}

For an abelian group $A$ let $Z_2(A)=\ker(M\otimes A)\subseteq A^{h_2}$ be the group of
handle $2$-cycles with coefficients in $A$.

\begin{fact}[the relative Pontryagin square; duality]\label{fact:relpont}
\begin{enumerate}
\item For a pair $(Y,Y')$ and $N$ even, the cochain formula of Fact~\ref{fact:pont} defines
$\Pq\colon H^2(Y,Y';\Z_N)\to H^4(Y,Y';\Z_{2N})$, with the properties
\textup{(P1)}--\textup{(P4)}, natural for maps of pairs \cite{Whitehead,MT}.
\item Let $Y_0\subseteq Y$ be compact oriented four-manifolds with boundary, $Y_0$ a
codimension-zero submanifold \textup{(}$\partial Y$ may be empty\textup{)}, and
$\iota\colon Y_0\to Y$ the inclusion. The extension by zero
$e\colon H^k(Y_0,\partial Y_0;A)\cong H^k(Y,Y\smallsetminus\mathrm{int}\,Y_0;A)\to
H^k(Y,\partial Y;A)$ corresponds under Lefschetz duality to
$\iota_*\colon H_{4-k}(Y_0;A)\to H_{4-k}(Y;A)$, and
$\langle e(\zeta),[Y,\partial Y]\rangle=\langle\zeta,[Y_0,\partial Y_0]\rangle$ for
$\zeta\in H^4(Y_0,\partial Y_0;A)$ \cite[Sec.~3.3]{Hatcher}, \cite[Ch.~VI]{BredonTG}; here
$Y_0$ carries the orientation induced from $Y$, and the first isomorphism is excision. By
\textup{(a)}, $e$ commutes with $\Pq$ and with cup products.
\end{enumerate}
\end{fact}

\begin{lemma}[the Pontryagin square of a handle cycle]\label{lem:handlepont}
\begin{enumerate}
\item $H_2(W;A)=Z_2(A)$, and $j_*\colon H_2(W;A)\to H_2(X;A)$ is surjective with kernel
$B_2(A)=\im(\partial_3\otimes A)$, where $j\colon W\to X$ is the inclusion.
\item The inclusion $\iota\colon W\to W^+$ induces on $H_2(\,\cdot\,;A)$ the inclusion
$Z_2(A)\subseteq A^{h_2}$.
\item Let $N$ be even, $x\in Z_2(\Z_N)$, and $\tilde x\in\Z^{h_2}$ any lift of $x$. Let
$\xi\in H^2(X;\Z_N)$ be the Poincar\'e dual of $j_*x$. Then
\[
\Pq(\xi)\equiv\tilde x^{\,T}\Lambda\,\tilde x\pmod{2N}.
\]
For every $N\ge2$, $\langle\xi\cup\xi,[X]\rangle\equiv x^T\Lambda x\pmod N$.
\end{enumerate}
\end{lemma}

\begin{proof}
(a) $W$ has no handles of index $3$, so $H_2(W;A)$ is the group of handle $2$-cycles; and
$H_2(X;A)=Z_2(A)/B_2(A)$ by cellular homology.

(b) Let $x\in Z_2(A)$. The $1$-cycle $\sum_ix_iK_i$ in $X_1$ has class
$(M\otimes A)x=0$ in $H_1(X_1;A)=A^{h_1}$, so it bounds a $2$-chain $c$ in $X_1$ with
coefficients in $A$, and $x$ is represented by the cycle $\sum_ix_i\,\mathrm{core}_i-c$.
Since $X_1\subseteq B^4\subseteq W^+$, the same chain is a cycle in $W^+$, and its class in
$H_2(W^+;A)=H_2(W^+,B^4;A)=A^{h_2}$ is read off from the coefficients of the cores: it is
$x$.

(c) Let $\xi_W\in H^2(W,\partial W;\Z_N)$ be the Lefschetz dual of $x$, and let $e_X$ and
$e_+$ be the extensions by zero into $X$ and into $(W^+,\partial W^+)$. By
Fact~\ref{fact:relpont}(b), $e_X(\xi_W)=\xi$, and $e_+(\xi_W)$ is the Lefschetz dual of
$\iota_*x$, which is $x\in\Z_N^{h_2}=H_2(W^+;\Z_N)$ by (b). Hence
\[
\langle\Pq(\xi),[X]\rangle=\langle\Pq(\xi_W),[W,\partial W]\rangle
=\langle\Pq(e_+\xi_W),[W^+,\partial W^+]\rangle .
\]
Now $W^+$ is simply connected, so $H_2(W^+;\Z_N)=H_2(W^+;\Z)\otimes\Z_N$ and every class
with coefficients in $\Z_N$ is the reduction of an integral class; thus
$e_+\xi_W=\rho_N(\hat v)$, where
$\hat v\in H^2(W^+,\partial W^+;\Z)$ is the Lefschetz dual of $\tilde x$. By \textup{(P1)}
and Fact~\ref{fact:kirby}(c),
$\Pq(\rho_N\hat v)=\langle\hat v\cup\hat v,[W^+,\partial W^+]\rangle=
\tilde x^{\,T}\Lambda\tilde x$ modulo $2N$. The statement on the cup square is proved in the
same way.
\end{proof}

The lemma says that the Pontryagin square of a class with non-zero Bockstein, which is not
the reduction of an integral class of $X$, can still be computed from an integral class: not
on $X$, but on the simply connected handlebody $W^+$ obtained by erasing the dots. The right
hand side does not depend on the lift because $N$ is even: replacing $\tilde x$ by
$\tilde x+Nz$ changes it by $2N\,\tilde x^{\,T}\Lambda z+N^2z^T\Lambda z\equiv0\pmod{2N}$.

\begin{theorem}[handle formula]\label{thm:handle}
Let $X$ be given by a Kirby diagram as above.
\begin{enumerate}
\item For $N$ even and $p\in\Z$,
\begin{gather*}
\sum_{x\in Z_2(\Z_N)}\ee\Bigl(\frac{p\,\tilde x^{\,T}\Lambda\tilde x}{2N}\Bigr)
=\frac{N^{h_3}}{|H^1(X;\Z_N)|}\,G_X(p),\qquad\text{and hence}\\
N^{h_1-h_2}\sum_{x\in Z_2(\Z_N)}\ee\Bigl(\frac{p\,\tilde x^{\,T}\Lambda\tilde x}{2N}\Bigr)
=N^{1-\chi(X)}\,Z_{N,p}(X).
\end{gather*}
\item For $N$ odd and $a\in\Z$,
$N^{h_1-h_2}\sum_{x\in Z_2(\Z_N)}\ee\bigl(a\,x^T\Lambda x/N\bigr)=N^{1-\chi(X)}\,\Zodd_{N,a}(X)$.
\item For every $N\ge1$,
$N^{h_1-h_2}\,|Z_2(\Z_N)|=|H^1(X;\Z_N)|$.
\end{enumerate}
\end{theorem}

\begin{proof}
(a) By Lemma~\ref{lem:handlepont}(a),(c) the summand is $\Theta_p$ of the Poincar\'e dual of
$j_*x$, and $j_*$ maps $Z_2(\Z_N)$ onto $H_2(X;\Z_N)\cong H^2(X;\Z_N)$ with fibres of order
$|B_2(\Z_N)|$. Since $\partial_4=0$, the group of $3$-cycles is $H_3(X;\Z_N)$, so
$|B_2(\Z_N)|=N^{h_3}/|H_3(X;\Z_N)|=N^{h_3}/|H^1(X;\Z_N)|$ by Poincar\'e duality. The second
form follows from $h_1-h_2+h_3=2-\chi$ and Definition~\ref{def:Z}. (b) is the same with the
cup square. (c) is the same with summand $1$, using
$|H^2(X;\Z_N)|\,N^{2-\chi}=|H^1(X;\Z_N)|^2$ (Fact~\ref{fact:basic}(d),(e)).
\end{proof}

\begin{example}[sphere bundles over $\RP^2$]\label{ex:kirbyRP2}
Let $W_f$ be a handlebody with one $1$-handle and one $2$-handle whose attaching circle
runs twice over the $1$-handle, with framing $f$, for instance the disc bundle over $\RP^2$
with oriented total space and Euler number $f$, and let $D_f$ be its double. A Kirby
diagram of $D_f$ is obtained by adding a $0$-framed meridian of the attaching circle, a
$3$-handle and a $4$-handle \cite{GS}; sliding over the meridian changes crossings of the
attaching circle, so $D_f$ depends only on the homotopy class of the attaching circle and on
the parity of $f$. So $h_1=1$, $h_2=2$, $h_3=1$, $M=(2\ \ 0)$ and
$\Lambda=\bigl(\begin{smallmatrix}f&1\\1&0\end{smallmatrix}\bigr)$; $\chi=2$,
$\pi_1=\Z_2$, $T=\Z_2$, $b_2=0$. The cycles are the $(x_1,x_2)$ with $2x_1=0$, and
Theorem~\ref{thm:handle}(a) gives
\[
Z_{N,p}(D_f)=\sum_{x_1\in\{0,N/2\}}\ee\Bigl(\frac{pfx_1^2}{2N}\Bigr)\sum_{x_2\in\Z_N}
\ee\Bigl(\frac{px_1x_2}N\Bigr)=\begin{cases}N&p\text{ odd,}\\
N\bigl(1+(-1)^{f\cdot\frac p2\cdot\frac N2}\bigr)&p\text{ even.}\end{cases}
\]
For $N=p=2$ this is $2(1+(-1)^f)$, so by Theorem~\ref{thm:known}(a) $D_f$ is spin iff $f$ is
even. For $f$ odd, $Z_{N,p}(D_f)$ is $N$ for $p$ odd, $0$ for $v_2(p)=v_2(N)=1$, and $2N$
otherwise. Since $T=\Z_2$, $b_1=b_2=0$ and $\hgt(D_f)=1$ for $f$ odd
\textup{(}Proposition~\xr{I}{4.23}\textup{)}, this is the value $\eps N|T/gT|$ of
Theorem~\ref{thm:main}, obtained here from the diagram alone: an independent check of the
vanishing criterion. \textup{(}The $D_f$ are the two $S^2$-bundles over $\RP^2$ with oriented
total space; compare
Example~\xr{I}{4.37}.\textup{)}
\end{example}

\subsection{Pointed ribbon categories and the invariant of B\"arenz and Barrett}

A \emph{quadratic form} on a finite abelian group $A$ is a map $q\colon A\to U(1)$ with
$q(-x)=q(x)$ such that $b_q(x,y)=q(x+y)q(x)^{-1}q(y)^{-1}$ is bimultiplicative. Its
\emph{radical} is $A^\perp=\{x:b_q(x,\cdot)=1\}$. On $\Z_N$ with $N$ even the quadratic
forms are $q_p(x)=\ee(px^2/2N)$, $p\in\Z_{2N}$; on $\Z_N$ with $N$ odd they are
$x\mapsto\ee(ax^2/N)$, $a\in\Z_N$. In both cases $b_q(x,y)=\ee(p\,xy/N)$, respectively
$\ee(2a\,xy/N)$, the radical is $N_1\Z_N\cong\Z_g$ with $g=\gcd(p,N)$, resp.\ $\gcd(a,N)$,
and for $N$ even
\begin{equation}\label{eq:qrad}
q_p(N_1y)=(-1)^{p_1N_1y},\qquad\text{so}\qquad q_p|_{A^\perp}=1\iff v_2(p)\neq v_2(N).
\end{equation}

\begin{fact}[pointed ribbon categories \cite{JS,DGNO,Bruguieres,Mueger}]\label{fact:pointed}
\begin{enumerate}
\item For every finite abelian group $A$ with a quadratic form $q$ there is a ribbon fusion
category $\mathcal C(A,q)$, unique up to ribbon equivalence, whose simple objects are the
elements of $A$, with tensor product the group law, all dimensions of simple objects equal
to $1$, twist
$\theta_x=q(x)$ and double braiding $c_{y,x}c_{x,y}=b_q(x,y)$. Its Kirby colour is
$\Omega=\sum_{x\in A}x$, with $d(\Omega)=|A|$.
\item The transparent simple objects are the elements of $A^\perp$, and the symmetric centre
is $\mathcal C(A,q)'=\mathcal C(A^\perp,q|_{A^\perp})$.
\item $\mathcal C(A,q)$ is modular iff $A^\perp=0$, and modularisable iff
$q|_{A^\perp}=1$. In that case $q$ descends to a non-degenerate form $\bar q$ on
$A/A^\perp$, and the modularisation is $\mathcal C(A/A^\perp,\bar q)$, with the functor
induced by the projection.
\end{enumerate}
\end{fact}

The braided category is determined by $(A,q)$ \cite{JS,DGNO}; its ribbon structures form a
torsor over the characters $\xi\colon A\to\{\pm1\}$, the structure belonging to $\xi$ having
dimensions $\xi(x)$ and twists $q(x)\xi(x)$ \cite{DGNO}. We always use the
structure with all dimensions equal to $1$. In a symmetric pointed category of this kind the
twist is a character with values $\pm1$. We say that the symmetric centre \emph{has a
non-trivial twist} if this character is not trivial; this is the super-Tannakian case. A
\emph{fermion} in the strict sense, a transparent object $f$ with $f\otimes f\cong1$ and
$\theta_f=-1$, exists in $\mathcal C(\Z_g,y\mapsto(-1)^y)$ iff $g\equiv2\pmod4$, namely
$f=g/2$; for $g\equiv0\pmod4$ the transparent objects with twist $-1$ are the odd $y$, none
of which has order two.

\begin{lemma}[coloured links in a pointed category]\label{lem:linkeval}
Let $K=K_1\sqcup\dots\sqcup K_n$ be a framed oriented link in $S^3$ with linking matrix
$\Lambda$, coloured by $x_1,\dots,x_n\in A$. Its evaluation in $\mathcal C(A,q)$ is
\[
\langle K(x_1,\dots,x_n)\rangle=\prod_iq(x_i)^{\Lambda_{ii}}\prod_{i<j}b_q(x_i,x_j)^{\Lambda_{ij}} .
\]
For $A=\Z_N$, $q=q_p$ this is $\ee\bigl(p\,\tilde x^{\,T}\Lambda\tilde x/2N\bigr)$.
\end{lemma}

\begin{proof}
All simple objects are invertible, and the colours are simple, so the morphism spaces
involved are one-dimensional. Changing a
crossing between two different components $i\ne j$ multiplies the evaluation by
$b_q(x_i,x_j)^{\pm1}$ and changes $\Lambda_{ij}$ by $\pm1$. Changing a crossing of a
component with itself multiplies it by $c_{x_i,x_i}^{\pm2}=b_q(x_i,x_i)^{\pm1}=
q(x_i)^{\pm2}$ and changes the writhe, hence the blackboard framing $\Lambda_{ii}$, by
$\pm2$. So both sides change in the same way, and crossing changes reduce to an unlink of
unknots, where the evaluation is $\prod_i\theta_{x_i}^{\Lambda_{ii}}$.
\end{proof}

\begin{fact}[B\"arenz--Barrett \cite{BB}]\label{fact:BB}
Let $\mathcal C$ be a spherical fusion category, $\mathcal D$ a ribbon fusion category with
trivial twist on its transparent objects, and $F\colon\mathcal C\to\mathcal D$ a pivotal
functor. For a Kirby diagram $L=U\sqcup K$ of $X$, colour the components of $U$, with
framing $0$, by $\Omega_{\mathcal D}$ and those of $K$ by $F\Omega_{\mathcal C}$. Then
\[
I_F(X)=\frac{\langle L(\Omega_{\mathcal D},F\Omega_{\mathcal C})\rangle}
{d(\Omega_{\mathcal C})^{h_2-h_1}\,\bigl(d(\Omega_{\mathcal D})\,d((F\Omega_{\mathcal C})')\bigr)^{h_1}}
\]
is an invariant of $X$, where $Y'$ denotes the transparent part of an object $Y$
\cite[Def.~3.6]{BB}. If $F$ is a full pivotal inclusion into a modular category
$\mathcal D$, then $I_F$ depends only on $\mathcal C$; it is denoted
$\widehat{CY}_{\mathcal C}$, and
$\widehat{CY}_{\mathcal C}(X)=CY_{\mathcal C}(X)\,d(\Omega_{\mathcal C})^{1-\chi(X)}$, where
$CY_{\mathcal C}$ is the Crane--Yetter state sum \cite[Prop.~6.1]{BB}. For a ribbon fusion
category $\mathcal C$ the functor $\mathcal C\to\mathcal Z(\mathcal C)$,
$Y\mapsto(Y,c_{Y,-})$, into the Drinfeld centre is such an inclusion \cite[Rem.~6.2]{BB}. In a modular category
$\mathcal D$, an unknot coloured $\Omega_{\mathcal D}$ that encircles strands with total
colour $Y$ equals $d(\Omega_{\mathcal D})$ times the projection of $Y$ onto its maximal
subobject that is a multiple of the unit \cite[Lemmas~2.46, 2.47]{BB}.
\end{fact}

\begin{definition}\label{def:Zq}
For a quadratic form $q$ on $\Z_N$ let $Z_q(X)=Z_{N,p}(X)$ if $N$ is even and $q=q_p$;
$Z_q(X)=\Zodd_{N,a}(X)$ if $N\ge3$ is odd and $q(x)=\ee(ax^2/N)$; and $Z_q(X)=1$ if $N=1$.
\end{definition}

\begin{theorem}[the Crane--Yetter invariant of $\mathcal C(\Z_N,q)$]\label{thm:CY}
Let $q$ be a quadratic form on $\Z_N$ and $\mathcal C=\mathcal C(\Z_N,q)$. For every closed
connected oriented smooth four-manifold $X$,
\[
\widehat{CY}_{\mathcal C}(X)=N^{1-\chi(X)}\,Z_q(X),\qquad CY_{\mathcal C}(X)=Z_q(X).
\]
\end{theorem}

\begin{proof}
Let $F\colon\mathcal C\to\mathcal D$ be a full ribbon inclusion into a modular category, for
instance $\mathcal D=\mathcal Z(\mathcal C)$. Expanding $F\Omega_{\mathcal C}=\sum_xF(x)$ on
each component of $K$,
$\langle L\rangle=\sum_{x\in\Z_N^{h_2}}\langle L(\Omega_{\mathcal D};F(x_1),\dots,F(x_{h_2}))\rangle$.
The circle $U_k$ bounds a disc in $S^3$ that meets $K_i$ with algebraic intersection number
$m_{ki}$; the strands through it carry invertible objects whose tensor product is
$F(\sum_im_{ki}x_i)$. This object is simple, and since $F$ is full it is the unit iff
$\sum_im_{ki}x_i=0$. By the last statement of Fact~\ref{fact:BB}, the circle $U_k$
therefore contributes the factor $d(\Omega_{\mathcal D})$ if $\sum_im_{ki}x_i=0$ and $0$
otherwise, and in the first case it can be removed. What remains is the link $K$ coloured by
$F(x_i)$, whose evaluation in $\mathcal D$ is its evaluation in $\mathcal C$, because $F$
preserves braiding and twist. By Lemma~\ref{lem:linkeval},
\[
\langle L\rangle=d(\Omega_{\mathcal D})^{h_1}\sum_{x\in Z_2(\Z_N)}
\prod_iq(x_i)^{\Lambda_{ii}}\prod_{i<j}b_q(x_i,x_j)^{\Lambda_{ij}} .
\]
In the normalisation, $d(\Omega_{\mathcal C})=N$, and the transparent part of
$F\Omega_{\mathcal C}$ in the modular category $\mathcal D$ is the unit, of dimension $1$.
So $\widehat{CY}_{\mathcal C}(X)=N^{h_1-h_2}\sum_{x\in Z_2(\Z_N)}\prod q^{\Lambda_{ii}}\prod
b_q^{\Lambda_{ij}}$, and Theorem~\ref{thm:handle} gives $N^{1-\chi}Z_q(X)$ in each of the
three cases of Definition~\ref{def:Zq}. The second formula follows from
Fact~\ref{fact:BB}.
\end{proof}

So Definition~\ref{def:Z} is the Crane--Yetter state sum, including its normalisation, and
Theorems~\ref{thm:main} and \ref{thm:odd} evaluate that state sum on every closed oriented
four-manifold. The values agree with those computed in \cite[Secs.~3.4, 6 and 7.2]{BB}:
$\widehat{CY}(S^1\times S^3)=N=d(\Omega)$, $\widehat{CY}(S^2\times S^2)=g/N=
d(\Omega_{\mathcal C'})/d(\Omega_{\mathcal C})$,
$\widehat{CY}(\CP^2)=\sum_x\theta_x/d(\Omega)$,
$\widehat{CY}(S^1\times S^1\times S^2)=Ng$, and for trivial $q$ the number
$|H^1(X;\Z_N)|$ of flat $\Z_N$-connections. In \cite{BB} the dimension of the state space of
a three-manifold $M$ is $\widehat{CY}(S^1\times M)/d(\Omega)$, which by
Proposition~\ref{prop:circle} is $|H^1(M;\Z_g)|$.

\subsection{The factorisation conjecture for pointed categories}\label{sec:BBconj}

B\"arenz and Barrett conjecture \cite[Conj.~8.1]{BB}: \emph{if $\mathcal C$ is a
modularisable ribbon fusion category with symmetric centre $\mathcal C'$ and modularisation
$\widetilde{\mathcal C}$, then
$\widehat{CY}_{\mathcal C}=\widehat{CY}_{\mathcal C'}\cdot\widehat{CY}_{\widetilde{\mathcal C}}$.}
Since $d(\Omega_{\mathcal C})=d(\Omega_{\mathcal C'})\,d(\Omega_{\widetilde{\mathcal C}})$ for
the categories considered here, the same identity then holds for the state sums
$CY=\widehat{CY}\cdot d(\Omega)^{\chi-1}$.
The symmetric centre of a modularisable category is the representation category of a finite
group. B\"arenz and Barrett note that the case of a supergroup is not treated in their paper
and that the invariant might then be sensitive to spin structures \cite[Sec.~8]{BB}.
Theorem~\ref{thm:BB}\textup{(b)} below is a separate result outside the scope of the
conjecture: for the pointed categories considered here the invariant detects whether a
Spin-$\Z_g$ structure exists. It does not depend on a choice of such a structure.

\begin{theorem}[the conjecture of B\"arenz and Barrett for $\mathcal C(\Z_N,q)$]\label{thm:BB}
Let $q$ be a quadratic form on $\Z_N$, $\mathcal C=\mathcal C(\Z_N,q)$, $g$ the order of the
radical of $q$ and $N_1=N/g$. Let $X$ be a closed connected oriented smooth four-manifold.
\begin{enumerate}
\item $\mathcal C$ is modularisable iff $N$ is odd, or $N$ is even, $q=q_p$ and
$v_2(p)\ne v_2(N)$. In that case $\mathcal C'=\mathcal C(\Z_g,1)$,
$\widetilde{\mathcal C}=\mathcal C(\Z_{N_1},\bar q)$, and
\begin{gather*}
\widehat{CY}_{\mathcal C}(X)=\widehat{CY}_{\mathcal C'}(X)\cdot
\widehat{CY}_{\widetilde{\mathcal C}}(X),\\
\widehat{CY}_{\mathcal C'}(X)=|H^1(X;\Z_g)|,\qquad
\widehat{CY}_{\widetilde{\mathcal C}}(X)=N_1^{1-\chi(X)/2}\,\omega^{\sigma(X)},
\end{gather*}
where $\omega$ is the eighth root of unity $\varphi(p_1,N_1)$ if $N_1$ is even,
$\jac{2p_1}{N_1}\eps_{N_1}$ if $N$ is even and $N_1$ is odd, and
$\jac{a_1}{N_1}\eps_{N_1}$ if $N$ is odd \textup{(}for $N_1=1$ the modularisation is trivial,
$\omega=1$ and $\widehat{CY}_{\widetilde{\mathcal C}}=1$\textup{)}. So Conjecture~8.1 of
\cite{BB} holds for $\mathcal C$. In terms of the state sums,
$CY_{\mathcal C'}(X)=g^{\chi(X)-1}|H^1(X;\Z_g)|=Z_{g,0}(X)$.
\item If $N$ is even, $q=q_p$ and $v_2(p)=v_2(N)$, then $\mathcal C$ is not modularisable:
$\mathcal C'=\mathcal C(\Z_g,y\mapsto(-1)^y)$ has a non-trivial twist. In this case
\begin{gather*}
\widehat{CY}_{\mathcal C'}(X)=
\begin{cases}|H^1(X;\Z_g)|&\text{if }X\text{ admits a Spin-}\Z_g\text{ structure,}\\
0&\text{otherwise,}\end{cases}\\
\widehat{CY}_{\mathcal C}(X)=\widehat{CY}_{\mathcal C'}(X)\cdot
\widehat{CY}_{\mathcal C(\Z_{N_1},q^\circ)}(X),
\end{gather*}
where $q^\circ(x)=\ee(2p_1x^2/N_1)$ is a non-degenerate form on the group $\Z_{N_1}$ of odd
order and $\widehat{CY}_{\mathcal C(\Z_{N_1},q^\circ)}(X)=N_1^{1-\chi/2}
\bigl(\jac{2p_1}{N_1}\eps_{N_1}\bigr)^{\sigma}$. A Spin-$\Z_g$ structure exists iff a
Spin-$\Z_N$ structure does. In terms of the state sums, $CY_{\mathcal C'}(X)=Z_{g,g}(X)$ is
$g^{\chi(X)-1}|H^1(X;\Z_g)|$ or $0$; for example on $S^4$ with $N=p=4$ the two normalisations
give $\widehat{CY}_{\mathcal C'}=1$ and $CY_{\mathcal C'}=4$.
\end{enumerate}
\end{theorem}

\begin{proof}
Modularisability and the description of $\mathcal C'$ and $\widetilde{\mathcal C}$ are
Fact~\ref{fact:pointed} with \eqref{eq:qrad}; for $N$ odd every form is trivial on its
radical, since $q(N_1y)=\ee(aN_1^2y^2/N)=\ee(a_1N_1y^2)=1$. By Theorem~\ref{thm:CY} every invariant in the statement is
$n^{1-\chi}Z_{q'}(X)$ for the corresponding form $q'$ on $\Z_n$, and
$N^{1-\chi}=g^{1-\chi}N_1^{1-\chi}$. So in (a) the claim is
$Z_q(X)=Z_{1_g}(X)\cdot Z_{\bar q}(X)$, where $1_g$ is the trivial form on $\Z_g$ and
$Z_{1_g}(X)=g^{\chi-1}|H^1(X;\Z_g)|$ by Theorem~\ref{thm:handle}(c).

\emph{$N$ even, $N_1$ even.} $\bar q=q_{p_1}$ on $\Z_{N_1}$, $Z_{\bar q}=Z_{N_1,p_1}$, and the
claim is Corollary~\ref{cor:product} with $\eps=1$.

\emph{$N$ even, $N_1$ odd, $p_1$ even.} $\bar q(x)=\ee((p_1/2)x^2/N_1)$, so
$Z_{\bar q}=\Zodd_{N_1,p_1/2}=N_1^{\chi/2}\bigl(\jac{p_1/2}{N_1}\eps_{N_1}\bigr)^\sigma$ by
Corollary~\ref{cor:odd}(a), and $\jac{p_1/2}{N_1}=\jac{2p_1}{N_1}$; so
$Z_{\bar q}=\Zodd_{N_1,2p_1}$, and the claim is again Corollary~\ref{cor:product}.

\emph{$N$ odd.} $\bar q(x)=\ee(a_1x^2/N_1)$, and by Theorem~\ref{thm:odd} and
Corollary~\ref{cor:odd}(a),
\[
\Zodd_{N,a}(X)=\bigl(g^{1-b_1+b_2}|T/gT|\bigr)\cdot
\Bigl(N_1^{1-b_1+b_2/2}\bigl(\jac{a_1}{N_1}\eps_{N_1}\bigr)^{\sigma}\Bigr)
=Z_{1_g}(X)\cdot\Zodd_{N_1,a_1}(X).
\]
The values of the two factors in (a) follow from these formulas and
Theorem~\ref{thm:known}(b).

(b) By \eqref{eq:qrad}, $q_p|_{A^\perp}$ is $y\mapsto(-1)^y$ on $\Z_g$, which is the form
$q_g$ on $\Z_g$ \textup{(}level $p=g$\textup{)}. By Theorems~\ref{thm:CY} and
\ref{thm:main}, $\widehat{CY}_{\mathcal C'}(X)=g^{1-\chi}Z_{g,g}(X)=
g^{1-\chi}\eps_X(g,g)\,g^{1-b_1}|T/gT|\,G_L(g)$, and $G_L(g)=g^{b_2}$ when $\eps_X(g,g)=1$;
so $\widehat{CY}_{\mathcal C'}(X)=\eps_X(g,g)\,|H^1(X;\Z_g)|$. By
Theorem~\ref{thm:spinZN}, $\eps_X(g,g)=1$ iff $X$ admits a Spin-$\Z_g$ structure, and
$\eps_X(g,g)=\eps_X(N,p)$ because $v_2(g)=v_2(N)$ (Corollary~\ref{cor:ht}(b)). The
factorisation is Corollary~\ref{cor:product}:
$Z_{N,p}=\eps_X(N,p)\,Z_{g,0}\,\Zodd_{N_1,2p_1}$, with
$\eps_X(N,p)Z_{g,0}=Z_{g,g}$ and $\Zodd_{N_1,2p_1}=Z_{q^\circ}$.
\end{proof}

\begin{corollary}[orthogonal sums]\label{cor:BBsum}
Let $(A,q)=\bigoplus_i(\Z_{n_i},q_i)$ be an orthogonal sum of cyclic groups with quadratic
forms. Then
\[
\widehat{CY}_{\mathcal C(A,q)}(X)=\prod_i\widehat{CY}_{\mathcal C(\Z_{n_i},q_i)}(X),
\]
and if $\mathcal C(A,q)$ is modularisable, Conjecture~8.1 of \cite{BB} holds for it.
\end{corollary}

\begin{proof}
The proof of Theorem~\ref{thm:CY} gives, for every $(A,q)$,
\[
\widehat{CY}_{\mathcal C(A,q)}(X)=|A|^{h_1-h_2}\sum_{x\in Z_2(A)}\ \prod_iq(x_i)^{\Lambda_{ii}}
\prod_{i<j}b_q(x_i,x_j)^{\Lambda_{ij}} .
\] For an orthogonal sum, $Z_2(A)$ is the product of the
groups $Z_2(\Z_{n_i})$ and the summand is the product of the summands. The radical of $q$ is
the sum of the radicals, $q$ is trivial on it iff every $q_i$ is trivial on its radical, and
then $\mathcal C'$ and $\widetilde{\mathcal C}$ correspond to the orthogonal sums of the
radicals and of the quotients. Apply Theorem~\ref{thm:BB}(a) to each summand.
\end{proof}

\begin{remark}[scope]\label{rem:BBscope}
\textup{(i)} Theorem~\ref{thm:BB} and Corollary~\ref{cor:BBsum} concern pointed categories
whose form is an orthogonal sum of cyclic ones. Forms on $2$-groups need not be of this
kind, e.g.\ the forms with Gram matrix
$\bigl(\begin{smallmatrix}0&1\\1&0\end{smallmatrix}\bigr)$ on $\Z_{2^k}^2$; for them the
handle formula holds, but Theorem~\ref{thm:main} would have to be extended from $\Z_N$ to
general coefficient groups. For categories that are not pointed the conjecture is not
addressed. \textup{(ii)} The proof uses the conjecture's two sides only through their
values: it does not construct a relation between the state sums. The geometric input is the
main theorem, in particular coefficient naturality of the Pontryagin square, which is what
produces the factor $|H^1(X;\Z_g)|$ in the presence of $2$-primary torsion.
\textup{(iii)} In case \textup{(b)} the symmetric centre is super-Tannakian, and its
normalised invariant counts flat $\Z_g$-connections on the manifolds with a Spin-$\Z_g$
structure and vanishes on the others. This suggests the form that Conjecture~8.1 should take
in general when the symmetric centre has a non-trivial twist: the factor of the centre is its
own Crane--Yetter invariant, which is no longer of Dijkgraaf--Witten type.
\end{remark}

\section{The other cohomological degrees}\label{ch:degrees}

Everything so far concerns $H^2(X;\Z_N)$. This section explains why, and says what the
groups in degrees $1$, $3$ and $4$ contribute. The answer has three parts. For bundles,
degree two and degree four are the only degrees that can occur
(Section~\ref{sec:degbundles}). For finite gauge theories without weights, the other degrees
give nothing beyond $b_1$, $\chi$ and $T$ (Section~\ref{sec:qform}). The one new phenomenon
is a coupling of degree one to degree two through the Bockstein: it is a background field
in the torsion Lagrangian $R_N$, and it shifts the vanishing condition of
Theorem~\ref{thm:main} (Section~\ref{sec:background}); Section~\ref{sec:anybackground} evaluates the sum with an
arbitrary background. Sections~\ref{sec:degbundles} and
\ref{sec:qform} are standard; Theorems~\ref{thm:background} and~\ref{thm:anybackground} are,
to the author's knowledge, new for manifolds with torsion.

\subsection{Which degrees classify bundles}\label{sec:degbundles}

\begin{fact}[\cite{BtD,Hatcher}]\label{fact:postnikov}
Let $G$ be a compact connected Lie group. Then $\pi_2(G)=0$ and $\pi_3(G)\cong\Z^s$, where
$s$ is the number of simple factors. Hence $\pi_2(BG)=\pi_1(G)$, $\pi_3(BG)=0$ and
$\pi_4(BG)\cong\Z^s$, and over a CW complex $Y$ of dimension at most four a principal
$G$-bundle has a characteristic class in $H^2(Y;\pi_1G)$, and $H^4(Y;\pi_3G)$ acts
transitively on the set of bundles with a given class. If $G$ is not connected, the first
invariant is the associated $\pi_0(G)$-bundle, a class in $H^1(Y;\pi_0G)$ when $\pi_0(G)$ is
abelian.
\end{fact}

So for Yang--Mills theory with connected gauge group there is no independent parameter in
degree three, because $\pi_2(G)=0$, and none in degree one: over a complex of dimension at
most four the obstructions to comparing two bundles lie in degrees two and four only.
Characteristic classes in degree three exist, for instance $W_3=\beta_2w_2$ for $SO(3)$,
which is non-zero exactly for the bundles without a $U(2)$-lift, but they are determined by
the flux. The topological sectors are
labelled by the flux in $H^2(X;\pi_1G)$ and one integer in $H^4(X;\Z)$ for each simple
factor, the instanton numbers; for
$PSU(N)$ these are complete and are related by the congruence of
Fact~\ref{fact:bundles}(c). The other two degrees enter only indirectly:
\begin{itemize}
\item \emph{Degree three} is the target of the Bockstein. The class
$\beta_Nw(P)\in T'[N]\subseteq H^3(X;\Z)$ is the obstruction to a $U(N)$-lift
(Theorem~\ref{thm:lift}), and the linking pairing of $T$ with $T'$ is what makes $R_N$ a
Lagrangian (Theorem~\ref{thm:lagr}(c)). In this sense degree three has been present
throughout, as the dual of the torsion in degree two.
\item \emph{Degree one} acts on bundles with connection by flat central twists: the group
$H^1(X;\Z_N)=\Hom(\pi_1X,\Z_N)$ acts on $SU(N)$-bundles with connection, by the tensor product
with flat $\Z_N$-bundles through the centre, without changing the
flux or the instanton number \textup{(}compare Theorem~\xr{III}{4.1}(a)\textup{)}, and its order is the
denominator in Definition~\ref{def:Z}. It classifies bundles only for disconnected gauge
groups.
\item \emph{Degree four.} For $SU(N)$-bundles $H^4(X;\Z_r)=\Z_r$ carries the instanton number
$k$ modulo $r$. The sum over instanton sectors can be restricted to the $k$ divisible by $r$
by the projector $\frac1r\sum_{j\bmod r}\ee(jk/r)$; in field-theoretic terms this is done
with a three-form gauge field, whose curvature is a four-form, and a scalar multiplier
\cite{Seiberg10,TU}. For $PSU(N)$-bundles the instanton number is fractional, its fractional
part is fixed by $\Pq$ of the flux, and one has to pass to an integral class such as
$2Nk=-p_1(\ad P)$ before reducing; so this datum is tied to degree two.
\end{itemize}

\subsection{Finite gauge theories in the other degrees}\label{sec:qform}

\begin{definition}\label{def:qform}
For $0\le q\le4$ the untwisted \emph{$\Z_N$ $q$-form gauge theory} has partition function
\[
Z^{(q)}_N(X)=\prod_{j=0}^{q}\bigl|H^{q-j}(X;\Z_N)\bigr|^{(-1)^j}.
\]
\end{definition}

For $q=1$ this is the number of flat $\Z_N$-bundles divided by the order of the gauge group
of the trivial one, i.e.\ untwisted Dijkgraaf--Witten theory \cite{DWit}; for $q=2$ it is
$Z_{N,0}(X)$.

\begin{proposition}\label{prop:qform}
\begin{enumerate}
\item For a triangulation $K$ of $X$ with $n_k$ simplices of dimension $k$,
\[
Z^{(q)}_N(X)=N^{-n_{q-1}+n_{q-2}-\cdots\pm n_0}\cdot\bigl|Z^q(K;\Z_N)\bigr| .
\]
So $Z^{(q)}_N$ is the sum over lattice $q$-form fields with a local normalisation, as in
Theorem~\xr{IV}{4.4}.
\item $Z^{(0)}_N=N$, $\;Z^{(1)}_N=|H^1(X;\Z_N)|/N$, $\;Z^{(2)}_N=N^{\chi-1}|H^1(X;\Z_N)|$,
$\;Z^{(3)}_N=N^{1-\chi}$, $\;Z^{(4)}_N=N^{\chi}$.
\item $Z^{(2)}_N=N^{\chi}\,Z^{(1)}_N$ and $Z^{(3)}_N=N^{-\chi}\,Z^{(0)}_N$.
\end{enumerate}
\end{proposition}

\begin{proof}
(a) $|Z^q|=|H^q|\,|B^q|$ and $|B^q|=N^{n_{q-1}}/|Z^{q-1}|$; induct on $q$. (b) By
Fact~\ref{fact:basic}(d), $|H^1|=N^{b_1}|T/NT|$ and $|H^2|=N^{b_2}|T/NT|^2$; by Poincar\'e
duality $|H^3|=|H^1|$ and $|H^4|=|H^0|=N$; and $\chi=2-2b_1+b_2$. (c) follows from (b).
\end{proof}

Part (c) is the duality between $q$-form and $(3-q)$-form gauge fields in four dimensions,
up to an Euler counterterm. The consequences for the question of this section are:
\begin{itemize}
\item the theories in degrees three and four see only $\chi$: the theory in degree four is
the invertible Euler factor $N^\chi$, and the theory in degree three is dual to the theory in
degree zero and is not invertible for $N>1$, since $Z^{(3)}_N(S^1\times S^3)=N$;
\item the theory in degree one is dual to the level $p=0$ of the theory in degree two, and
sees $|H^1(X;\Z_N)|$, i.e.\ $b_1$ and $|T/NT|$, hence $T$ as $N$ varies;
\item so without weights no degree sees more than $(b_1,\chi,T)$, which
Theorem~\xr{I}{4.22} already contains.
\end{itemize}
What distinguishes degree two is that it is the middle degree: it is the only degree in
which a class pairs with itself, so the only one with a quadratic weight, and the invariants
$\sigma\bmod8$ and $\hgt(X)$ are seen only through that weight.

\begin{remark}[weights involving several degrees]\label{rem:actions}
Let $a\in H^1(X;\Z_N)$, $B\in H^2(X;\Z_N)$, $c\in H^3(X;\Z_N)$. By the K\"unneth formula and
the low-dimensional homology of Eilenberg--MacLane spaces \cite{EM}, the group
$H^4\bigl(K(\Z_N,1)\times K(\Z_N,2)\times K(\Z_N,3);U(1)\bigr)$ of universal weights is, for
$N$ even, $\Z_{2N}\oplus\Z_N\oplus\Z_N$, generated by $\Pq(B)$, by $a\cup c$, and by
$a\cup\rho_N\beta_NB$; such couplings appear in \cite{KT2}. The three summands are
$\Gamma(\Z_N)=\Z_{2N}$, the tensor product of $H_1$ and $H_3$, and the $\mathrm{Tor}$ term of
$H_1$ and $H_2$, and the three generators are detected on $\CP^2$, on $S^1\times S^3$ and on
$S^1\times L(N,1)$ respectively. We do not use this
classification. The second weight pairs two different groups perfectly, so it has no
parity phenomena:
$\sum_{a,c}\ee(k\langle a\cup c,[X]\rangle/N)=|H^1(X;\Z_N)|\cdot|H^1(X;\Z_{\gcd(k,N)})|$. The
third is the subject of the next section.
\end{remark}

\subsection{Coupling degree one to degree two: torsion backgrounds}\label{sec:background}

\begin{lemma}\label{lem:bockcouple}
For $a\in H^1(X;\Z_N)$ and $B\in H^2(X;\Z_N)$,
\[
\langle a\cup\rho_N\beta_NB,[X]\rangle=\langle\rho_N\beta_Na\cup B,[X]\rangle
=b_N\bigl(\rho_N(\beta_Na),B\bigr),
\]
and $\beta_N$ maps $H^1(X;\Z_N)$ onto $T[N]$. So a weight
$\ee\bigl(m\langle a\cup\rho_N\beta_NB,[X]\rangle/N\bigr)$ is a linear coupling of $B$ to
the class $m\,\rho_N(\beta_Na)$ in the torsion Lagrangian $R_N$.
\end{lemma}

\begin{proof}
$\tilde\beta=\rho_N\beta_N$ is the Bockstein of $0\to\Z_N\to\Z_{N^2}\to\Z_N\to0$, a
derivation: $\tilde\beta(a\cup B)=\tilde\beta a\cup B-a\cup\tilde\beta B$. On
$H^3(X;\Z_N)$ it vanishes, because $\beta_N$ takes values in the torsion of
$H^4(X;\Z)\cong\Z$. The image of $\beta_N$ on $H^1$ is the $N$-torsion of $H^2(X;\Z)$.
\end{proof}

For $N$ even, $p\in\Z$ and $u\in T$ let
\[
G_X(p;u)=\sum_{x\in H_N}\ee\Bigl(\frac{p\,\Pq(x)}{2N}\Bigr)\,\ee\Bigl(\frac{b_N(x,\rho_Nu)}N\Bigr)
=\sum_{x\in H_N}\Theta_p(x)\,\ee\bigl(\lambda(u,\beta_Nx)\bigr),
\]
the Gauss sum with background $\rho_N(u)\in R_N$; the second form is
Theorem~\ref{thm:lagr}(c). As before $g=\gcd(p,N)$.

\begin{theorem}[torsion backgrounds]\label{thm:background}
Let $X$ be a closed connected oriented four-manifold, $N$ even, $p\in\Z$ and $u\in T$.
\begin{enumerate}
\item If $v_2(p)\ne v_2(N)$, then $G_X(p;u)=[\,u\in gT\,]\cdot G_X(p)$.
\item If $v_2(p)=v_2(N)$ and $L$ is odd, then $G_X(p;u)=0$.
\item If $v_2(p)=v_2(N)$ and $L$ is even, write $w_2(X)=\rho_2(\tau)$ with $\tau\in T$. Then
\[
G_X(p;u)=\bigl[\,u\equiv\tfrac g2\tau\pmod{gT}\,\bigr]\cdot|T/NT|\,|T/gT|\,G_L(p),
\qquad G_L(p)\ne0 .
\]
\end{enumerate}
So for $L$ even there is exactly one class $\alpha_X(N,p)\in T/gT$ of torsion backgrounds
with non-zero sum: $\alpha=0$ if $v_2(p)\ne v_2(N)$ and $\alpha=\frac g2\tau$ if
$v_2(p)=v_2(N)$. The sum at $u\equiv\alpha$ has the value that Theorem~\ref{thm:main} gives
when $\eps=1$, and $\alpha_X(N,p)=0$ iff $\eps_X(N,p)=1$.
\end{theorem}

The class $\frac g2\tau$ is well defined in $T/gT$ because $\tau$ is defined modulo $2T$.

\begin{proof}
Write $\psi_u(x)=\ee(\lambda(u,\beta_Nx))$, a character of $H_N$ that is constant on cosets
of $R_N^\perp=\ker\beta_N$. The proof of Lemma~\xr{I}{4.5} therefore applies
unchanged and gives $G_X(p;u)=\sum_{x\in S_p}\Theta_p(x)\psi_u(x)$. On $S_p$,
$\beta_Nx\in T'[g]$, and the annihilator of $T'[g]$ in $T$ is $gT$ (proof of
Lemma~\xr{I}{4.9}); so $\psi_u|_{S_p}$ depends only on $u$ modulo $gT$ and is trivial iff
$u\in gT$. Let $K=\iota_*H^2(X;\Z_g)$ as in Lemma~\xr{I}{4.6}. The coefficient map
$\iota$ extends to a map from $0\to\Z\xrightarrow{g}\Z\to\Z_g\to0$ to
$0\to\Z\xrightarrow{N}\Z\to\Z_N\to0$ that is the identity on the first term, so
$\beta_N\iota_*=\beta_g$, which maps onto $T'[g]$. Hence
\begin{equation}\label{eq:psiK}
\psi_u|_K\text{ is trivial}\iff u\in gT\iff\psi_u|_{S_p}\text{ is trivial.}
\end{equation}

(a) In Cases A and B of the proof of Theorem~\ref{thm:main}, $\Theta_p$ is constant on
cosets of $K$ in $S_p$. Summing over such a coset gives the factor $\sum_{k\in K}\psi_u(k)$,
which is $0$ unless $u\in gT$ by \eqref{eq:psiK}; and if $u\in gT$, then $\psi_u=1$ on $S_p$
and the sum is $G_X(p)$.

(b), (c) In Case C, $\Theta_p=\chi F$ with $F$ constant on cosets of $K$ and
$\chi(x)=(-1)^{\langle w_2\cup\red_2x,[X]\rangle}$. Write
$w_2=\rho_2(\hat w_L+\tau)$ with $\hat w_L\in\Lt$ characteristic and $\tau\in T$. By
Theorem~\ref{thm:lagr}(c) for $N=2$ and Lemma~\xr{I}{4.6}(a),
\[
(-1)^{\langle\rho_2\tau\cup\red_2x,[X]\rangle}=\ee\bigl(\lambda(\tau,\beta_2\red_2x)\bigr)
=\ee\bigl(\lambda(\tfrac N2\tau,\beta_Nx)\bigr)=\psi_{\frac N2\tau}(x),
\]
and on $S_p$ this equals $\psi_{\frac g2\tau}(x)$, because
$\frac N2\tau-\frac g2\tau=\frac{N_1-1}2\,g\tau\in gT$ ($N_1$ is odd in Case~C). So on $S_p$
\[
\Theta_p\,\psi_u=F\cdot\chi_L\cdot\psi_{u'},\qquad
\chi_L(x)=(-1)^{\langle\rho_2\hat w_L\cup\red_2x,[X]\rangle},\qquad u'=u+\tfrac g2\tau .
\]
If $L$ is odd, choose $\hat l\in\Lt$ with $\hat w_L\cdot\hat l$ odd and put
$k=\rho_N(N_1\hat l)\in K$. Translation by $k$ preserves $S_p$, $F$ and $\psi_{u'}$, and
multiplies $\chi_L$ by $(-1)^{N_1\hat w_L\cdot\hat l}=-1$; so the sum is zero. If $L$ is
even, $\hat w_L\in2\Lt$ and $\chi_L=1$. Summing $F\psi_{u'}$ over cosets of $K$ gives $0$
unless $u'\in gT$ by \eqref{eq:psiK}, and if $u'\in gT$ the sum is $\sum_{S_p}F$, which was
evaluated in Step~C3: it is $|T/NT|\,|T/gT|\,G_L(p)$. Finally $-\frac g2\tau\equiv\frac g2\tau$
modulo $gT$, and $\frac g2\tau\in gT$ iff some representative of $\tau$ modulo $2T$ lies in
$T[g/2]$, i.e.\ iff $w_2\in\rho_2(T[g/2])=\rho_2(T[N/2])$.
\end{proof}

So the factor $\eps_X(N,p)$ of Theorem~\ref{thm:main} is the value at $u=0$ of an indicator
function on $T/gT$. The $w_2$-twist does not destroy the theory at the levels with
$v_2(p)=v_2(N)$; it moves the admissible torsion background from $0$ to $\frac g2\tau$.
Arbitrary backgrounds $C\in H_N$ are treated in Theorem~\ref{thm:anybackground}.

\begin{example}\label{ex:background}
\textup{(a)} Enriques surface, $\tau=K_X$, $T/2T=\Z_2$. For $N=2$, $p=2$ and for $N=6$,
$p\in\{2,6,10\}$, where $Z_{N,p}=0$, the sum with background $\rho_N(K_X)$ is non-zero; for
$N=2$ it is $\sum_x(-1)^{\Pq(x)+b(x,w_2)}=|H|$, as it must be since
$\Pq(x)\equiv b(x,w_2)\pmod2$. \textup{(b)} $X_2$ with $N=p=4$: $\alpha=2\tau\ne0$ in
$T/4T=\Z_4$, so $G_{X_2}(4;u)\ne0$ exactly for $u=2\tau$. \textup{(c)} Direct checks:
for $S^1\times L(4,1)$ and $N=4$, Example~\xr{I}{4.34} gives
$G_X(p;j\tau)=4\sum_{b_1:\,pb_1\equiv0\,(4)}i^{jb_1}$, which is $16\,[4\mid j]$ for $p=0$,
$8\,[2\mid j]$ for $p=2$ and $4$ for $p=1$, in agreement with \textup{(a)} of the theorem.
\end{example}

\begin{corollary}[a $\Z_N$ gauge field coupled through the Bockstein]\label{cor:coupled}
Let $N$ be even, $p,m\in\Z$, and suppose that $L$ is even or $v_2(p)\ne v_2(N)$. Then
\[
\sum_{a\in H^1(X;\Z_N)}\ \sum_{B\in H^2(X;\Z_N)}\Theta_p(B)\,
\ee\Bigl(\frac{m\langle a\cup\rho_N\beta_NB,[X]\rangle}N\Bigr)
=N^{b_1}\,n_m\,|T/NT|\,|T/gT|\,G_L(p),
\]
where $n_m=\#\{t\in T[N]:mt\equiv\alpha_X(N,p)\pmod{gT}\}$. For example, for $X_k$ with
$N=p=2^a$, $a\le k$, and $m=1$, the sum is non-zero iff $k\le2a-1$, although
$Z_{N,N}(X_k)=0$.
\end{corollary}

\begin{proof}
By Lemma~\ref{lem:bockcouple} the inner sum is $G_X(p;m\beta_Na)$, and $\beta_N$ maps
$H^1(X;\Z_N)$ onto $T[N]$ with kernel of order $N^{b_1}$; apply
Theorem~\ref{thm:background}. For $X_k$: $T=\Z_{2^k}$, $T[N]=2^{k-a}T$,
$\alpha=2^{a-1}\tau$, and $2^{k-a}j\equiv2^{a-1}\pmod{2^a}$ is solvable iff $k-a\le a-1$.
\end{proof}

So through the Bockstein a flat $\Z_N$ gauge field supplies exactly the backgrounds in $R_N$
of the form $\rho_N(t)$ with $t\in T[N]$; these can be few, for instance none but $0$ for
$T=\Z_4$ and $N=2$. Whether one of them compensates the $w_2$-twist is decided by the
height. Let $v_2(p)=v_2(N)=a$, let $L$ be even and $h=\hgt(X)$. If $h<a$, then $\alpha=0$.
If $h\ge a$, decompose the $2$-primary part of $T$ into cyclic groups of orders $2^{k_i}$;
then $h$ is the largest $k_i$ for which the coordinate of $\tau$ is odd, and in such a
coordinate with $k_i\ge a$ the congruence $mt\equiv\frac g2\tau$ for $t\in T[N]$ reads
$m\,2^{k_i-a}j\equiv2^{a-1}\pmod{2^a}$, which is solvable iff $k_i\le2a-1-v_2(m)$; the other
coordinates admit the solution $0$. So $n_m\ne0$ iff $h<a$ or $h\le2a-1-v_2(m)$, and then
$n_m$ is the order of the kernel of $T[N]\to T/gT$, $t\mapsto mt$. The coupled sum therefore
depends only on $T$ and $\hgt(X)$, and no new invariant of $X$ appears. This is consistent
with the observation of \cite[App.~E]{HLS} that on such manifolds the natural gauge field is
a twisted one; we do not pursue the comparison.

\subsection{Arbitrary backgrounds}\label{sec:anybackground}

The sum with an arbitrary background can be reduced to the sum without background at a
shifted label. For $N$ even, $p\in\Z$ and $C\in H_N$ let
\[
G_X(p;C)=\sum_{x\in H_N}\Theta_p(x)\,\ee\Bigl(\frac{b_N(x,C)}N\Bigr),
\]
so that $G_X(p;\rho_Nu)$ is the sum of Theorem~\ref{thm:background}. Let
$j\colon\Z_2\to\Z_N$, $1\mapsto N/2$.

\begin{theorem}[arbitrary backgrounds]\label{thm:anybackground}
Let $X$ be a closed connected oriented four-manifold, $N$ even, $p\in\Z$, $g=\gcd(p,N)$ and
$C\in H_N=H^2(X;\Z_N)$. Put $p'=p$ and $c=0$ if $v_2(p)\ne v_2(N)$, and $p'=p+N$ and
$c=j_*w_2(X)\in H_N$ if $v_2(p)=v_2(N)$. Then $\gcd(p',N)=g$, $G_X(p')\ne0$, and
\[
G_X(p;C)=\begin{cases}0&\text{if }C+c\notin gH_N,\\[2pt]
G_X(p')\,\Theta_{p'}(y)^{-1}&\text{if }C+c=p'y\text{ with }y\in H_N.\end{cases}
\]
The value in the second case does not depend on the choice of $y$, and
$|G_X(p')|=|T/NT|\,|T/gT|\,(Ng)^{b_2/2}$.
\end{theorem}

\begin{proof}
If $v_2(p)=v_2(N)$, then $\Theta_{p+N}(x)\Theta_p(x)^{-1}=(-1)^{\Pq(x)}=
(-1)^{\langle w_2\cup\red_2x,[X]\rangle}$ by Lemma~\ref{lem:natural}(c), and
$b_N(j_*w_2,x)=\frac N2\langle w_2\cup\red_2x,[X]\rangle$ in $\Z_N$; so in both cases
\[
\Theta_p(x)=\Theta_{p'}(x)\,\ee\Bigl(\frac{b_N(x,c)}N\Bigr),\qquad
G_X(p;C)=\sum_{x\in H_N}\Theta_{p'}(x)\,\ee\Bigl(\frac{b_N(x,C+c)}N\Bigr).
\]
Clearly $\gcd(p+N,N)=\gcd(p,N)$, and $v_2(p')\ne v_2(N)$ in both cases, because the sum of
two integers with the same $2$-adic valuation has a larger one. So $\eps_X(N,p')=1$ and
$G_X(p')=|T/NT|\,|T/gT|\,G_L(p')\ne0$ by Theorem~\ref{thm:main}, with
$|G_L(p')|=(Ng)^{b_2/2}$. Let $D=\{d\in H_N:p'd=0\}$. Since $b_N$ is perfect, $D$ is the
radical of $p'b_N$ and $D^\perp=p'H_N=gH_N$. For $d\in D$, \textup{(P2)} gives
$\Theta_{p'}(x+d)=\Theta_{p'}(x)\Theta_{p'}(d)$; so translation by $d$ multiplies
$G_X(p')$ by $\Theta_{p'}(d)$, and $\Theta_{p'}|_D=1$ because $G_X(p')\ne0$. Translating
the summation variable in $G_X(p;C)$ by $d\in D$ therefore multiplies the sum by
$\ee(b_N(d,C+c)/N)$, and the sum vanishes unless $C+c\in D^\perp$. If $C+c=p'y$, then
$\Theta_{p'}(x)\,\ee(p'b_N(x,y)/N)=\Theta_{p'}(x+y)\,\Theta_{p'}(y)^{-1}$ by \textup{(P2)}, and
the sum is $G_X(p')\Theta_{p'}(y)^{-1}$. Two choices of $y$ differ by an element of $D$,
on which $\Theta_{p'}$ is trivial and which is orthogonal to $p'y$.
\end{proof}

For $C=\rho_Nu$ with $u\in T$ this gives Theorem~\ref{thm:background} again. If $L$ is odd and
$v_2(p)=v_2(N)$, the free part of $c$ is not in $gH_N$ and there is no solution. If $L$ is
even and $w_2=\rho_2(\tau)$, then $c=\rho_N(\frac N2\tau)$, and since $R_N$ is a direct
summand of $H_N$ \textup{(}Lemma~\xr{I}{3.3}\textup{)}, $\rho_N(u+\frac N2\tau)\in gH_N$ iff
it lies in $gR_N$, i.e.\ iff $u+\frac N2\tau\in gT$, i.e.\ $u\equiv\frac g2\tau\pmod{gT}$. The theorem also
covers the backgrounds that are not $U(N)$-liftable. On simply connected manifolds it is
the support condition of \cite[App.~B]{ACL}: the sum is supported on the backgrounds that
are congruent to $c$ modulo $g$.

\section{Open problems and limitations}\label{sec:openII}

\begin{question}[background fields]\label{q:background}
Theorem~\ref{thm:anybackground} evaluates $\sum_{x\in H_N}\Theta_p(x)\,\ee(b_N(x,C)/N)$ for
an arbitrary background $C\in H^2(X;\Z_N)$, extending the support condition of
\cite[App.~B]{ACL} from the simply connected case. Describe the result as the partition
function of the twisted $\Z_g$ gauge theory of \cite[App.~E]{HLS} coupled to $C$, and extend
it to the coefficient groups of Question~\ref{q:statesum}.
\end{question}

\begin{question}[state sums and the extended theory]\label{q:statesum}
Theorem~\ref{thm:CY} identifies $Z_{N,p}$ with the Crane--Yetter invariant of
$\mathcal C(\Z_N,q_p)$, and Theorem~\ref{thm:BB} proves the factorisation conjecture of
\cite{BB} for orthogonal sums of cyclic forms. Extend Theorem~\ref{thm:main} to arbitrary
finite coefficient groups with a quadratic form, which would cover all pointed ribbon
categories; and describe the state spaces and mapping class group actions of the theory at
degenerate levels on three-manifolds with torsion. Proposition~\ref{prop:circle} gives the
dimensions, and the trace of a mapping class is $Z_{N,p}$ of its mapping torus.
\end{question}

\medskip\noindent\textbf{Limitations.} The definitions and results quoted from \cite{BB} are stated as Facts; relative to these Facts the proofs are complete.

\section*{Acknowledgements}
\addcontentsline{toc}{section}{Acknowledgements}
The author started this work a few years ago by asking to what extent the higher cohomology
of background spaces affects the quantum field theories on them. From this question grew the
(unpublished) series of preprints \emph{Towers, torsion and monodromy in gauge theory}, from
which the present series of preprints was derived. The AI systems Claude Opus 5.5 (Anthropic)
and ChatGPT Sol 6.1 (OpenAI) were used heavily in the investigation. Quite frankly, without
them the author would not have achieved the results in these papers. The validation code used
to validate the formulas and theorems in the papers was written entirely with the help of
Claude Opus 5.5.

\appendix
\section{Computer checks}\label{app:checks}

The proofs do not depend on computation. The statements of this paper that can be tested on finite
data were tested with the Python package \texttt{torsion-validation}, which accompanies the series:
Theorem~\ref{thm:handle}(a)--(c) on Kirby diagrams of $S^4$, $S^1\times S^3$, $\CP^2$, $\CPb$,
$S^2\times S^2$, $T^2\times S^2$, the manifolds $X_{k,f}$, their connected sums and random doubles; the
radical of $q_p$ and the modularisability criterion; Theorem~\ref{thm:BB} in both cases and
Corollary~\ref{cor:BBsum}, by evaluating the state sums of $\mathcal C$, of its symmetric centre and of
its modularisation separately; Lemma~\ref{lem:linkeval} under crossing and framing changes. On ordered
$\Delta$-complexes of $S(3\gamma)$, $S^1\times L(n,q)$ and $S^1\times\RP^3$ (see Appendix~A of Paper~I),
Proposition~\ref{prop:qform}, Lemma~\ref{lem:bockcouple}, Remark~\ref{rem:actions},
Theorem~\ref{thm:background}, Example~\ref{ex:background} and Corollary~\ref{cor:coupled} are verified
class by class in exact cyclotomic arithmetic.

The package was written with the help of Claude Opus 5.5; the package, its documentation and the table from statements to checks are available upon request. The command \texttt{tcv run --full} reproduces all checks.


\begin{thebibliography}{99}
\bibitem{BrI} L. H. Brewis, \emph{Torsion, quadratic refinements and covers in four-dimensional gauge theory I: The topological sector at every discrete theta angle}, arXiv:2612.02707.
\bibitem{BrII} L. H. Brewis, \emph{Torsion, quadratic refinements and covers in four-dimensional gauge theory II: Crane--Yetter invariants of pointed categories and torsion backgrounds}, arXiv:2612.04424.
\bibitem{BrIII} L. H. Brewis, \emph{Torsion, quadratic refinements and covers in four-dimensional gauge theory III: Flux sectors along covers and instantons on the Enriques surface}, preprint, 2026.
\bibitem{BrIV} L. H. Brewis, \emph{Torsion, quadratic refinements and covers in four-dimensional gauge theory IV: Global forms, fillings and lattice Yang--Mills theory with flux}, preprint, 2026.
\bibitem{ACL} A. Apte, C. C\'ordova, H. T. Lam, \emph{Obstructions to gapped phases from non-invertible symmetries}, Phys. Rev. B 108 (2023) 045134, arXiv:2212.14605.
\bibitem{AHS} M. F. Atiyah, N. J. Hitchin, I. M. Singer, \emph{Self-duality in four-dimensional Riemannian geometry}, Proc. Roy. Soc. London A 362 (1978) 425--461.
\bibitem{AST} O. Aharony, N. Seiberg, Y. Tachikawa, \emph{Reading between the lines of four-dimensional gauge theories}, JHEP 08 (2013) 115, arXiv:1305.0318.
\bibitem{BB} M. B\"arenz, J. Barrett, \emph{Dichromatic state sum models for four-manifolds from pivotal functors}, Comm. Math. Phys. 360 (2018) 663--714, arXiv:1601.03580.
\bibitem{BredonTG} G. E. Bredon, \emph{Topology and geometry}, Graduate Texts in Mathematics 139, Springer, 1993.
\bibitem{Bruguieres} A. Brugui\`eres, \emph{Cat\'egories pr\'emodulaires, modularisations et invariants des vari\'et\'es de dimension 3}, Math. Ann. 316 (2000) 215--236.
\bibitem{BtD} T. Br\"ocker, T. tom Dieck, \emph{Representations of compact Lie groups}, Graduate Texts in Mathematics 98, Springer, 1985.
\bibitem{CTW} M. Cheng, N. Tantivasadakarn, C. Wang, \emph{Loop braiding statistics and interacting fermionic symmetry-protected topological phases in three dimensions}, Phys. Rev. X 8 (2018) 011054, arXiv:1705.08911.

\bibitem{CKY} L. Crane, L. H. Kauffman, D. N. Yetter, \emph{State-sum invariants of 4-manifolds}, J. Knot Theory Ramifications 6 (1997) 177--234.
\bibitem{CY93} L. Crane, D. N. Yetter, \emph{A categorical construction of 4D topological quantum field theories}, in: Quantum topology, World Scientific, 1993, 120--130.
\bibitem{DGNO} V. Drinfeld, S. Gelaki, D. Nikshych, V. Ostrik, \emph{On braided fusion categories I}, Selecta Math. 16 (2010) 1--119, arXiv:0906.0620.
\bibitem{DK} S. K. Donaldson, P. B. Kronheimer, \emph{The geometry of four-manifolds}, Oxford University Press, 1990.
\bibitem{DT} C. Delcamp, A. Tiwari, \emph{On 2-form gauge models of topological phases}, JHEP 05 (2019) 064, arXiv:1901.02249.
\bibitem{DWit} R. Dijkgraaf, E. Witten, \emph{Topological gauge theories and group cohomology}, Comm. Math. Phys. 129 (1990) 393--429.
\bibitem{DW} A. Dold, H. Whitney, \emph{Classification of oriented sphere bundles over a 4-complex}, Ann. of Math. 69 (1959) 667--677.
\bibitem{EM} S. Eilenberg, S. MacLane, \emph{On the groups $H(\Pi,n)$, II: methods of computation}, Ann. of Math. 60 (1954) 49--139.
\bibitem{GKSW} D. Gaiotto, A. Kapustin, N. Seiberg, B. Willett, \emph{Generalized global symmetries}, JHEP 02 (2015) 172, arXiv:1412.5148.
\bibitem{GS} R. E. Gompf, A. I. Stipsicz, \emph{4-manifolds and Kirby calculus}, Amer. Math. Soc., 1999.
\bibitem{Hatcher} A. Hatcher, \emph{Algebraic topology}, Cambridge University Press, 2002.
\bibitem{HLS} P.-S. Hsin, H. T. Lam, N. Seiberg, \emph{Comments on one-form global symmetries and their gauging in 3d and 4d}, SciPost Phys. 6 (2019) 039, arXiv:1812.04716.
\bibitem{JS} A. Joyal, R. Street, \emph{Braided tensor categories}, Adv. Math. 102 (1993) 20--78.
\bibitem{Kirby} R. C. Kirby, \emph{The topology of 4-manifolds}, Lecture Notes in Math. 1374, Springer, 1989.
\bibitem{KS} A. Kapustin, N. Seiberg, \emph{Coupling a QFT to a TQFT and duality}, JHEP 04 (2014) 001, arXiv:1401.0740.
\bibitem{KT2} A. Kapustin, R. Thorngren, \emph{Higher symmetry and gapped phases of gauge theories}, in: Algebra, geometry, and physics in the 21st century, Progr. Math. 324, Birkh\"auser/Springer, 2017, 177--202, arXiv:1309.4721.
\bibitem{KT} A. Kapustin, R. Thorngren, \emph{Topological field theory on a lattice, discrete theta-angles and confinement}, Adv. Theor. Math. Phys. 18 (2014) 1233--1247, arXiv:1308.2926.
\bibitem{MS} J. W. Milnor, J. D. Stasheff, \emph{Characteristic classes}, Princeton University Press, 1974.
\bibitem{MT} R. E. Mosher, M. C. Tangora, \emph{Cohomology operations and applications in homotopy theory}, Harper and Row, 1968.
\bibitem{Mueger} M. M\"uger, \emph{Galois theory for braided tensor categories and the modular closure}, Adv. Math. 150 (2000) 151--201.
\bibitem{Seiberg10} N. Seiberg, \emph{Modifying the sum over topological sectors and constraints on supergravity}, JHEP 07 (2010) 070, arXiv:1005.0002.
\bibitem{Steenrod} N. E. Steenrod, \emph{Products of cocycles and extensions of mappings}, Ann. of Math. 48 (1947) 290--320.
\bibitem{tH79} G. 't Hooft, \emph{A property of electric and magnetic flux in non-abelian gauge theories}, Nucl. Phys. B 153 (1979) 141--160.
\bibitem{tH81} G. 't Hooft, \emph{Some twisted self-dual solutions for the Yang--Mills equations on a hypertorus}, Commun. Math. Phys. 81 (1981) 267--275.
\bibitem{Thorngren} R. Thorngren, \emph{TQFT, symmetry breaking, and finite gauge theory in 3+1D}, Phys. Rev. B 101 (2020) 245160, arXiv:2001.11938.

\bibitem{TU} Y. Tanizaki, M. \"Unsal, \emph{Modified instanton sum in QCD and higher-groups}, JHEP 03 (2020) 123, arXiv:1912.01033.
\bibitem{Whitehead} J. H. C. Whitehead, \emph{On simply connected, 4-dimensional polyhedra}, Comment. Math. Helv. 22 (1949) 48--92.
\bibitem{Woodward} L. M. Woodward, \emph{The classification of principal $PU_n$-bundles over a 4-complex}, J. London Math. Soc. (2) 25 (1982) 513--524.
\end{thebibliography}
\end{document}